\documentclass[pdflatex,sn-mathphys-num]{sn-jnl}% Math and Physical Sciences Numbered Reference Style
\usepackage{graphicx}%
\usepackage{multirow}%
\usepackage{amsmath,amssymb,amsfonts}%
\usepackage{amsthm}%
\usepackage{mathrsfs}%
\usepackage{tikz}
\usetikzlibrary{calc,positioning,fit}
\tikzset{
  vertex/.style={
    circle,
    draw,
    fill=white,
    minimum size=5mm,
    inner sep=0pt
  },
  edge/.style={
    thick
  }
}
\usepackage[title]{appendix}%
\usepackage{xcolor}%
\usepackage{textcomp}%
\usepackage{manyfoot}%
\usepackage{booktabs}%
\usepackage{algorithm}%
\usepackage{algorithmicx}%
\usepackage{algpseudocode}%
\usepackage{algpseudocodex}
\usepackage{listings}
\usepackage{multicol}
\usepackage{multirow}
\usepackage{makecell}
\makeatletter
\def\cline#1{\@cline#1\@nil}
\makeatother
\usepackage{placeins}
\theoremstyle{thmstyleone}%
\newtheorem{theorem}{Theorem}%  meant for continuous numbers
\newtheorem{proposition}[theorem]{Proposition}% 
\newtheorem{lemma}[theorem]{Lemma}
\newtheorem{corollary}[theorem]{Corollary}
\newtheorem{conjecture}{Conjecture}% to get separate numbers for theorem and proposition etc.

\theoremstyle{thmstyletwo}%
\newtheorem{remark}{Remark}%

\theoremstyle{thmstylethree}%
\newcounter{cases}
\newcounter{subcases}[cases]

\newcommand{\case}{
  \par\stepcounter{cases}%
  \setcounter{subcases}{0}%
  \noindent\textbf{Case \thecases.}
}

\newenvironment{Case}
{
    \setcounter{cases}{0}
    \setcounter{subcases}{0}
}
{
    \par
}

\begin{document}

\title[Locating and neighbor-locating chromatic numbers of Moore cages of girth $5$ and $6$]{Locating and neighbor-locating chromatic numbers of Moore cages of girth $5$ and $6$}


\author[1]{\fnm{G.} \sur{Araujo-Pardo}}\email{garaujo@im.unam.mx}\equalcont{These authors contributed equally to this work.}

\author*[2]{\fnm{N.} \sur{Cordero-Michel}}\email{ncordero@cua.uam.mx}
\equalcont{These authors contributed equally to this work.}

\author[2]{\fnm{D.} \sur{Gonz\'alez-Moreno}}\email{dgonzalez@cua.uam.mx}
\equalcont{These authors contributed equally to this work.}

\author[3]{\fnm{C.} \sur{Hernando}}\email{gcarmen.hernando@upc.edu}\equalcont{These authors contributed equally to this work.}

\affil[1]{\orgdiv{Instituto de Matem\'aticas}, \orgname{Universidad Nacional Aut\'onoma de M\'exico}, \orgaddress{%\city{Mexico City},
\country{Mexico}}}

\affil[2]{\orgdiv{Departamento de Matem\'aticas Aplicadas y Sistemas}, \orgname{Universidad Aut\'onoma Metropolitana - Cuajimalpa}, \orgaddress{%\city{Mexico City}, 
\country{Mexico}}}

\affil[3]{\orgdiv{Departamento de Matem\'aticas}, \orgname{Universitat Polit\`ecnica de Catalunya}, \orgaddress{%\city{City}, 
\country{Spain}}}


\abstract{A $k$-coloring of a graph $G$ is a $k$-partition $\Pi = \{S_1,\dots , S_k\}$ of $V(G)$ into independent sets, called colors. A $k$-coloring is called {\emph{neighbor-locating}} if for every pair of vertices $\{u,v\}$ belonging to the same color $S_i$, the set of colors of the neighborhood of $u$ is different from the set of colors of the neighborhood of $v$. The \emph{neighbor-locating chromatic number}, denoted by $\chi_{\stackrel{}{NL}}(G)$, is the minimum cardinality of a neighbor-locating coloring of $G$.
A $k$-coloring of a graph $G$ is a \emph{locating coloring} if for each pair of vertices $\{u,v\}$ belonging to the same color $S_i$, there exists a color class $S_j$ such that $d(u,S_j)\neq d(v,S_j)$.
The \emph{locating chromatic number}, $\chi_{\stackrel{}{L}}(G)$, is the minimum cardinality of a locating coloring of $G$.
In this paper we study  these kinds of colorings for Moore cages of girth $5$ and $6$, specifically for Hoffman-Singleton graph (the unique Moore cage of girth $5$ for which these parameters are unknown) and, for the incidence graphs of the projective planes (the Moore cages of girth $6$).}

%%================================%%
%% Sample for structured abstract %%
%%================================%%




\maketitle

\section{Introduction and definitions}\label{sec1}

We use simple graphs and standard graph theory terms from \cite{Chartrand2016}. A $k$-coloring of a graph $G$ is a $k$-partition $\Pi = \{S_1,\dots, S_k\}$ of $V(G)$ into independent sets, called colors. A $k$-coloring is called {\emph{neighbor-locating}} (or NL-coloring or $k$-NL-coloring, for short) if for every pair of vertices $\{u,v\}$ belonging to the same color $S_i$, the set of colors of the neighborhood of $u$ is different from the set of colors of the neighborhood of $v$.
The \emph{neighbor-locating chromatic number}, $\chi_{\stackrel{}{NL}}(G)$, is the minimum cardinality of a neighbor-locating coloring of $G$.

\begin{sloppypar}
Neighbor-locating colorings were introduced independently in \cite{BA, AGHMP2}. Bounds and results for several graph families and graph operations can be found in \cite{AGHMP2,aghmptrees,ChFNSS0}.
NL-colorings have been studied in several graph families: paths \cite{aghmptrees}, cycles \cite{aghmptrees}, complete graphs \cite{AGHMP2}, Minkowski graphs \cite{AGHMP2}, some Johnson graphs \cite{AGHMP2} and sparse graphs \cite{ChFNSS}.
The behavior of $\chi_{\stackrel{}{NL}}(G)$ under various graph operations has also been studied \cite{hmpagOperations, GM}.
\end{sloppypar}

A $k$-coloring of a graph $G$ is a \emph{locating coloring} if for each pair of vertices $\{u,v\}$ belonging to the same color $S_i$, there exists a color class $S_j$ such that $d(u,S_j)\neq d(v,S_j)$, where $d(u,S_j)=$ min$\{d(u,w)  : \ w\in S_j \}$. Also, for each vertex $u\in V(G)$, the \textit{color code} of $u$ with respect to $\Pi$ is the $k$-tuple $c_{\stackrel{}{\Pi}}(u)=(d(u,S_1),\ldots,d(u,S_k))$. Observe that, if $\Pi$ is a locating coloring, then $c_{\stackrel{}{\Pi}}(u)\neq c_{\stackrel{}{\Pi}}(v)$ for each pair of vertices $\{u,v\}$ in $G$.
The \emph{locating chromatic number}, $\chi_{\stackrel{}{L}}(G)$, is the minimum cardinality of a locating coloring of $G$. The concept of locating coloring was introduced in 2002 by Chartrand \textit{et al}. \cite{Ch}. This notion combines graph coloring and metric dimension and has been studied in several papers \cite{A, A2, A3, A4}.

A $(r,g)$-\emph{graph} is  a graph in which each vertex has exactly $r$ neighbors, and whose shortest cycle has length $g$. The number $g$ is called the $\emph{girth}$ of the graph. The $(r,g)$-graphs are known to exist for all $r \geq 2$ and $g \geq 3$. An $(r,g)$-\emph{cage} is a $(r,g)$-graph with the smallest possible number of vertices.
The minimum number of vertices that an $(r,g)$-graph can have is bounded below by the Moore bound. Counting the vertices whose distance from a given vertex (when $g$ is odd) or edge (when $g$ is even) is at most 
$\lfloor (g-1)/2\rfloor $ gives the following bound.
    \begin{theorem}[Moore bound]
    Let $G$ be a $(r,g)$-graph with $r>2$. Then the order of $G$ is at least $n_0(r,g)$, where
    $$n_0(r,g)= 
\begin{cases}
\frac{r(r-1)^{\frac{g-1}{2}}-2}{r-2}, \quad\text{if g is odd;}\\
\frac{2(r-1)^\frac{g}{2}-2}{r-2}, \quad\text{~~if g is even.}
\end{cases}$$
    \end{theorem}

Cages that reach this bound are called \emph{Moore cages}, and they are called $(r,g)$-Moore cages (for more information of the cage problem see \cite{A24, A25,ExooJaj08}).

Examples of Moore cages are the following: the cycles of order $n$  are the $(2,n)$-Moore cages, the complete graphs of order $n$ are the $(n-1,3)$-Moore cages, the complete bipartite graphs of order $n=2r$ are the $(r,4)$-Moore cages, the \emph{Petersen graph} is the $(3,5)$-Moore cage, the \emph{Hoffman-Singleton graph} is the $(7,5)$-Moore cage and the incidence (or Levi) graphs of the projective planes of order $q$ are the $(q+1,6)$-Moore cages, for instance, the $(3,6)$-Moore cage is the \emph{Heawood graph}, that is the incidence graph of the projective plane of order $2$. 

Locating coloring and neighbor-locating coloring have been studied in several of these graph families as cycles, complete graphs, complete bipartite graphs, and Petersen graph  \cite{AGHMP2, aghmptrees, Ch, S} (see Theorem \ref{xnlCnKnP}). In this paper, we study these parameters for incidence graphs of projective planes.

The incidence graph (or Levi graph) of a projective plane is the bipartite graph whose two parts are the points and the lines of the plane. A point and a line are adjacent precisely when the point lies on the line. Before giving an algebraic description of the plane and its incidence graph, we recall that a projective plane is an \emph{incidence geometry}, with a set $\mathcal P$ of points, a set $\mathcal L$ of lines, and an incidence relation between them. In a projective plane, each line contains at least two points, and any two distinct points determine a unique line. 

A \emph{Projective Plane} is an incidence geometry in which every pair of lines intersects at exactly one point. A projective plane is called \emph{non-degenerate} if there exist four points such that no three of them lie on the same line.

In a finite nondegenerate projective plane, every point lies on exactly $q+1$ lines and every line contains exactly $q+1$ points, where the integer $q\geq 2$ is called the \emph{order} of the plane. A projective plane of order $q$ has exactly $q^2+q+1$ points and the same number of lines. Interchanging the roles of points and lines yields the dual projective plane, which also has order $q$.

For every prime power $q$, the finite field $\mathbb{F}_q$ gives rise to the Desarguesian projective plane $\mathrm{PG}(2,q)$ of order $q$. We use this algebraic construction throughout the paper. When $q$ is prime, $\mathbb{F}_q$ is the field of integers modulo $q$.

For $q\in\{2,3,4,5,7,8\}$, every projective plane of order $q$ is isomorphic to $\mathrm{PG}(2,q)$. At order $9$, however, there are four projective planes up to isomorphism, of which only $\mathrm{PG}(2,9)$ is Desarguesian.

For orders that are not prime powers, the existence question remains open in general. Nonexistence has been established for certain orders, including $q=6$. See \cite{Vanlint2001} for further discussion of existence and uniqueness.

%\ga{We will also use several distinguished point sets in the projective plane $\mathrm{PG}(2,q)$. A $2$-arc is a set of points no three of which are collinear. If $q$ is an odd prime power, the maximum size of a $2$-arc is $q+1$, and a $2$-arc of this size is called an \emph{oval}. If $q$ is an even prime power, so that $q=2^{\alpha}$, the maximum size is $q+2$, and a $2$-arc of this size is called a \emph{hyperoval}. We refer the reader to \cite{kiss2019} for further background on projective planes and incidence geometries.} 

%Having introduced definitions and established notation in the present Section.

The structure of the paper is as follows. 
In Section \ref{def}, we  show  preliminary results and some basic properties that will be used later. The remainder of the work will focus on the study of coloring parameters in the Moore cages of girth $5$ and $6$.

In Section \ref{section: HS}, we study the Hoffman-Singleton graph, the unique Moore cage of girth 5 where is not known the locating and neighbor-locating chromatic numbers. Section \ref{section: girth 6} is devoted to the incidence graphs of projective planes of order $q$.
In Section \ref{bounds} we present some general bounds of the NL-chromatic number in terms of the order of the projective plane or in terms of the locating chromatic number.
Section \ref{xnl_peques} examines the locating and the neighbor-locating chromatic number  for small values of the order $q$. Specifically, the exact value of these parameters is obtained for $q = 2, 3$. For $q=4, 5$, bounds better than the general ones are shown. For $q>5$, in Section \ref{cota_superior}, an upper bound of these parameters is obtained. The paper concludes by presenting some open problems in Section \ref{open_problems}, and in \ref{appendix A}, we show the algorithm used for various calculations.

\section{Previous and basic results}\label{def}

Observe that a neighbor-locating coloring is a locating coloring. Then, for a general graph $G$, we have 
$$\chi(G) \leq\chi_{\stackrel{}{L}}(G) \leq\chi_{\stackrel{} {NL}}(G),$$
where $\chi(G)$ is the chromatic number of  $G$.

Inequality may be strict, even in Moore cages, as happens in large cycles, for example:
 $$\chi (C_{24})=2 < \chi_{\stackrel{}{L}}(C_{24})=4 < \chi_{\stackrel{}{NL}}(C_{24})=5.$$

Furthermore, it is also known that if the diameter of the graph is 2, then $\chi_{\stackrel{}{L}}(G) = \chi_{\stackrel{}{NL}}(G)$ (\cite{AGHMP2}).

General bounds on the order of the graph $G$, expressed as a function of the maximum degree and $\chi_{\stackrel{}{NL}}(G)$ are known  (see \cite{AGHMP2}). 

\begin{theorem}\label{z1}
Let $G$ be a connected graph of order $n\geq 2$, maximum degree $\Delta$ and  $\chi_{\stackrel{}{NL}}(G)=k$.
Then,
%\vskip -0.4cm
$$\displaystyle{n\le \min\{k\, (2^{k-1}-1), \ \  \ k \sum_{j=1}^{\Delta } \binom{k-1}{j}}\}.$$
\end{theorem}

In this paper, in Section \ref{bounds} we obtain tighter bounds for the Hoffman-Singleton graph and for incidence graphs of projective planes.

The neighbor-locating chromatic number of cycles, complete graphs and complete bipartite graphs is known from work done in \cite{AGHMP2} and \cite{aghmptrees}. The locating chromatic number of cycles is also known \cite{Ch}.
Specifically, the following results are obtained.

\begin{theorem} \cite{AGHMP2, aghmptrees, Ch} \label{xnlCnKnP}
Let $C_n$ be the cycle of order $n$, $K_n$ be the complete graph of order $n$,  $K_{r,r}$ be the complete bipartite graph of order $n=2r$, then: %and $P$ be the Petersen graph, then:

\begin{itemize}
  \item[i)] $\chi_{\stackrel{}{L}}(K_n)=\chi_{\stackrel{}{NL}}(K_n)=n$.
  \item[ii)] $\chi_{\stackrel{}{L}}(K_{r,r})=\chi_{\stackrel{}{NL}}(K_{r,r})=2r=n$.
  \item[iii)] $\chi_{\stackrel{}{L}}(C_n)=3$ if $n$ is odd.
  \item[iv)] $\chi_{\stackrel{}{L}}(C_n)=4$ if $n\geq 4$ is even.
  \item[v)] $\chi_{\stackrel{}{NL}}(C_n)=3$ if $n \in \{ 3,5,7,9\}$.
  \item[vi)] $\chi_{\stackrel{}{NL}}(C_n)=4$ if $n \in \{ 4,6,8 \}$.
  \item[vii)] If $k\geq 4$, $ \ell(k)=\frac{k^3-k^2}{2}$ and $\ell(k-1)<n \leq \ell(k)$, then:
  \begin{itemize}
      \item[vii.i)] $\chi_{\stackrel{}{NL}}(C_n)=k$ if $n\neq \ell(k)-1$.
      \item[vii.ii)] $\chi_{\stackrel{}{NL}}(C_n)=k+1$ if $n= \ell(k)-1$.
  \end{itemize}
%\nc{ \item[viii)] $\chi_{\stackrel{}{L}}(P)=4$.}

\end{itemize}
\end{theorem}

In the remainder of the paper, we will focus on the study of the locating and neighbor-locating chromatic numbers of Moore-cages of girths 5 and 6. % the incidence graph of projective planes.

\section{Moore-cages of girth 5}\label{section: HS}

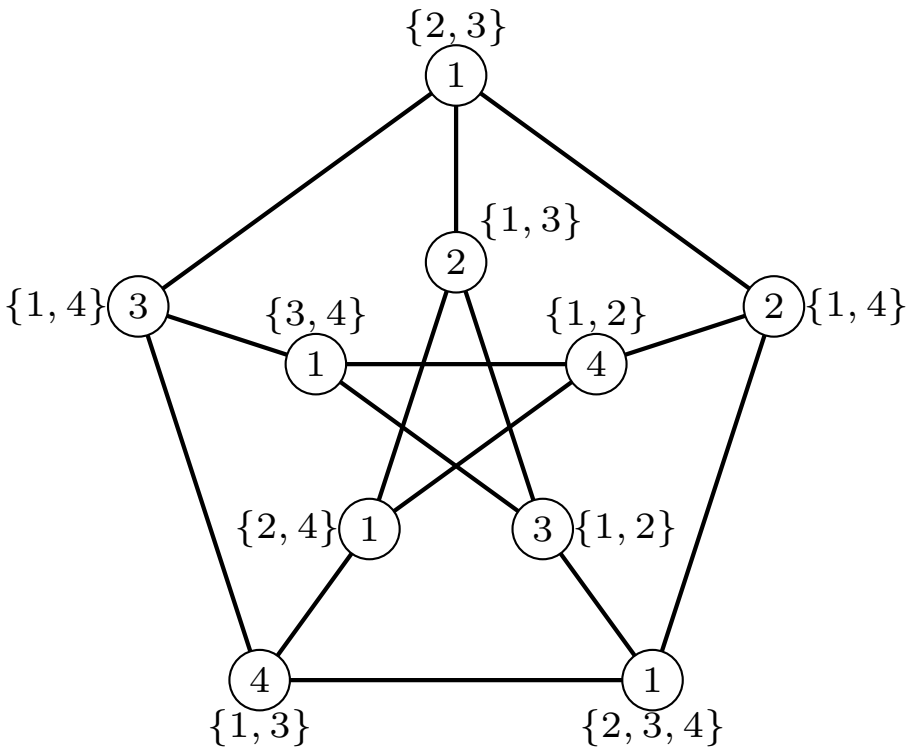
\begin{figure}[t]
	\centering
	%\includegraphics[width=0.7\linewidth]{screenshot001}
	%\includegraphics{XNLPetersen.pdf}
	%\footnotesize
    \begin{tikzpicture}[
    vertex/.style={
        circle,
        draw,
        fill=white,
        minimum size=4mm,
        inner sep=0pt
    },
    scale=1.3,
    edge/.style={thick},
    every node/.style={font=\footnotesize}
]
% ==================================================
% COORDENADAS DE LOS VERTICES
% ==================================================
% Pentagono exterior
\foreach \i in {0,...,4} {
    \coordinate (P\i) at ({90-72*\i}:1.7);
}
% Estrella interior
\foreach \i in {0,...,4} {
    \coordinate (Q\i) at ({90-72*\i}:0.75);
}
% ==================================================
% ARISTAS
% ==================================================
% Ciclo exterior
\foreach \i in {0,...,4} {
    \pgfmathtruncatemacro{\j}{mod(\i+1,5)}
    \draw[edge] (P\i) -- (P\j);
}
% Estrella interior
\foreach \i in {0,...,4} {
    \pgfmathtruncatemacro{\j}{mod(\i+2,5)}
    \draw[edge] (Q\i) -- (Q\j);
}
% Aristas entre el exterior y el interior
\foreach \i in {0,...,4} {
    \draw[edge] (P\i) -- (Q\i);
}
% ==================================================
% VERTICES Y ETIQUETAS
% ==================================================
\foreach \i in {0,...,4} {
    \node[vertex] at (P\i) {};
    %\node[above right=1pt] at (P\i) {$v_{\i}$};
}
\node at (P0) {$1$};
\node at (P1) {$2$};
\node at (P2) {$1$};
\node at (P3) {$4$};
\node at (P4) {$3$};
\node[above=2pt] at (P0) {$\{2,3\}$};
\node[right=2pt] at (P1) {$\{1,4\}$};
\node[below=2pt] at (P2) {$\{2,3,4\}$};
\node[below=2pt] at (P3) {$\{1,3\}$};
\node[left=2pt] at (P4) {$\{1,4\}$};

\foreach \i in {0,...,4} {
    \node[vertex] at (Q\i) {};
    %\node[below left=1pt] at (Q\i) {$u_{\i}$};
}
\node at (Q0) {$2$};
\node at (Q1) {$4$};
\node at (Q2) {$3$};
\node at (Q3) {$1$};
\node at (Q4) {$1$};

\node[above right=0.8pt] at (Q0) {$\{1,3\}$};
\node[above =2pt] at (Q1) {$\{1,2\}$};
\node[right =2pt] at (Q2) {$\{1,2\}$};
\node[left =2pt] at (Q3) {$\{2,4\}$};
\node[above =2pt] at (Q4) {$\{3,4\}$};

\end{tikzpicture}

\caption{A 4-NL-coloring of the Petersen graph}
\label{fig:Petersen}
\end{figure}

There are three known Moore cages of girth 5, the (2,5)-Moore cage is the cycle of order 5, $C_5$, the (3,5)-Moore cage is the Petersen graph, $P$, and the (7,5)-Moore cage is the Hoffman-Singleton graph, $H$. As mentioned in Theorem \ref{xnlCnKnP}, $\chi_{\stackrel{}{L}}(C_5)=\chi_{\stackrel{}{NL}}(C_5)=3$. Concerning the Petersen graph it is known  $\chi_{\stackrel{}{L}}(P)=4$ \cite{S}, and since the diameter is two, it follows $\chi_{\stackrel{}{NL}}(P)=4$ (see Figure \ref{fig:Petersen}). In this section, we study both parameters for the Hoffman-Singleton graph $H$. We prove that $6\le \chi_{\stackrel{}{L}}(H)=\chi_{\stackrel{}{NL}}(H)\le 7$, the equality $\chi_{\stackrel{}{L}}(H)=\chi_{\stackrel{}{NL}}(H)$ holds as $H$ has diameter 2.

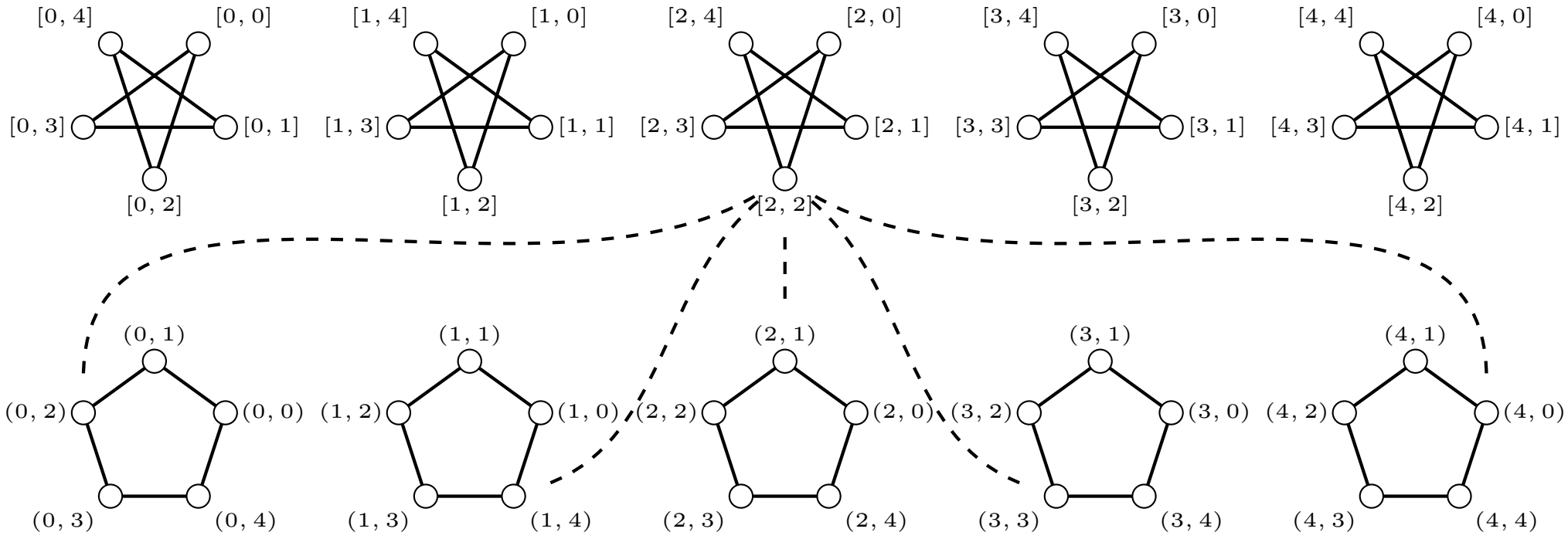
\begin{figure}[t]
    \centering
    \begin{tikzpicture}[
    %vertex/.style={circle, draw, fill=white, inner sep=1.8pt},
     vertex/.style={
    circle,
    draw,
    fill=white,
    minimum size=2mm,
    inner sep=0pt
    },
    scale=0.71,
    every node/.style={font=\tiny}
]

    % ==================== FILA SUPERIOR: ESTRELLAS ====================

\foreach \s in {0,...,4} {

    \coordinate (P\s-center) at (\s*3.8,4);

    % Coordenadas de los vértices
    \foreach \k/\labelpos/\sub in {
        0/above right/0,
        1/right/1,
        2/below/2,
        3/left/3,
        4/above left/4
    } {
        \def\angle{54-\k*72}
        \coordinate (P\s-\k) at
            ($ (P\s-center) + (\angle:0.9) $);
    }

    % Aristas
    \draw[thick]
        (P\s-0) -- (P\s-2) --
        (P\s-4) -- (P\s-1) --
        (P\s-3) -- cycle;
}

% Ahora dibujamos TODOS los vértices
\foreach \s in {0,...,4} {
    \foreach \k/\labelpos/\sub in {
        0/above right/0,
        1/right/1,
        2/below/2,
        3/left/3,
        4/above left/4
    } {
        \node[vertex] at (P\s-\k) {};
        \node[\labelpos=0.5pt] at (P\s-\k) {$[\s,\sub]$};
    }
}

    % ==================== FILA INFERIOR: PENTÁGONOS ====================

\foreach \t in {0,...,4} {

    \coordinate (Q\t-center) at (\t*3.8,0);

    % Coordenadas de los vértices
    \foreach \k/\labelpos/\sub in {
        0/right/0,
        1/above/1,
        2/left/2,
        3/below left/3,
        4/below right/4
    } {
        \def\angle{18+\k*72}
        \coordinate (Q\t-\k) at
            ($ (Q\t-center) + (\angle:0.9) $);
    }

    % Aristas
    \draw[thick]
        (Q\t-0) -- (Q\t-1) --
        (Q\t-2) -- (Q\t-3) --
        (Q\t-4) -- cycle;
}

% Ahora dibujamos TODOS los vértices
\foreach \t in {0,...,4} {
    \foreach \k/\labelpos/\sub in {
        0/right/0,
        1/above/1,
        2/left/2,
        3/below left/3,
        4/below right/4
    } {
        \node[vertex] at (Q\t-\k) {};
        \node[\labelpos=0.2pt] at (Q\t-\k) {$(\t,\sub)$};
    }
}

    % ==================== LÍNEAS DISCONTINUAS DESDE [2,2] ====================
    % El vértice [2,2] es (P2-2). Se conecta a sus 5 vecinos matemáticos en Q:
    \draw[thick, dashed, shorten <= 3mm, shorten >= 3mm] (P2-2) to[out=220, in=20] (Q1-4); % Con (1,4)
    \draw[thick, dashed, shorten <= 5mm, shorten >= 5mm] (P2-2) -- (Q2-1); % Con (2,1)
    \draw[thick, dashed, shorten <= 3mm, shorten >= 3mm] (P2-2) to[out=320, in=160] (Q3-3); % Con (3,3)
    
    % Arcos largos exteriores hacia los extremos inferiores
    \draw[thick, dashed, shorten <= 3mm, shorten >= 3mm] (P2-2) to[out=210, in=90] (Q0-2); % Con (0,2)
    \draw[thick, dashed, shorten <= 3mm, shorten >= 3mm] (P2-2) to[out=330, in=90] (Q4-0); % Con (4,0)

\end{tikzpicture}
    \caption{The Hoffman-Singleton graph. The edges in $\{(x,y)[m,b]\colon y=mx+b\}$ are not drawn, except for those incident to $[2,2]$}
    \label{fig:HS}
\end{figure}

Let $H$ be the Hoffman-Singleton graph. Where $V(H)=\{(x,y)\colon x,y\in \mathbb{Z}_5\}\cup \{[m,b]\colon m,b\in \mathbb{Z}_5\}$ and $E(H)=\{(x,y)[m,b]\colon y=mx+b\}\cup \{(x,y)(x,y+1)\colon x,y\in\mathbb{Z}_5\} \cup \{[m,b][m,b+2]\colon m,b\in\mathbb{Z}_5\}$, see Figure \ref{fig:HS}.

\begin{proposition}
    Let $H$ be the Hoffman-Singleton graph, then $6\le\chi_{\stackrel{}{L}}(H)=\chi_{\stackrel{}{NL}}(H)\le 7$.
\end{proposition}
\begin{proof}
Table \ref{tab:H} gives a 7-NL-coloring. Since $H$ has
diameter 2, its locating and neighbor-locating chromatic
numbers coincide.
Suppose that $H$ has a neighbor-locating coloring with at most five colors.
For vertices in the same color class, the neighboring color sets are distinct. Moreover, any two vertices in the same class have a common neighbor, since
they are nonadjacent and $H$ has diameter 2. Thus these sets
form an intersecting family on  at most four colors, containing at
most $2^3=8$ members: complementary subsets cannot both occur.
Consequently, $50=|V(H)|\le5\cdot8=40$, a contradiction.
\end{proof}

\begin{table}[!t]
\caption{A 7-NL-coloring of the Hoffman-Singleton graph $H$}
\label{tab:H}
\centering

\begin{tabular*}{\textwidth}
{@{\extracolsep{\fill}}p{0.48\textwidth}p{0.48\textwidth}@{}}

\begin{minipage}[t]{\linewidth}
\vspace{0pt}
\centering
% AQUÍ VA COMPLETA LA PRIMERA TABLA
\begin{tabular}{|c|c|c|}
\hline
\makecell{\textbf{Color} \\ \textbf{class}} & \textbf{Vertex} & \makecell{\textbf{Neighboring} \\ \textbf{Colors}} \\ \hline \hline
% --- Clase C1 ---
\multirow{9}{*}{$S_1$} 
& (0,2) &  {2, 4, 5, 6} \\ \cline{2-3}
& (0,4) &  {2, 3, 4, 5, 6, 7} \\ \cline{2-3}
& (1,1) &  {2, 3, 4, 6} \\ \cline{2-3}
& (2,2) &  {2, 4, 6, 7} \\ \cline{2-3}
& (4,1) &  {2, 5, 6, 7} \\ \cline{2-3}
& (4,3) &  {2, 3, 4, 6, 7} \\ \cline{2-3}
& [0,0] &  {3, 4, 5, 6, 7} \\ \cline{2-3}
& [1,1] &  {2, 3, 6, 7} \\ \cline{2-3}
& [4,1] &  {2, 4, 5, 6, 7} \\ \hline \hline
% --- Clase C2 ---
\multirow{8}{*}{$S_2$} 
& (0,1) &  {1, 3, 6, 7} \\ \cline{2-3}
& (1,2) &  {1, 4, 5, 6, 7} \\ \cline{2-3}
& (2,1) &  {1, 3, 4, 5, 6} \\ \cline{2-3}
& (3,1) &  {4, 5, 6, 7} \\ \cline{2-3}
& [0,4] &  {1, 3, 5, 6, 7} \\ \cline{2-3}
& [1,2] &  {1, 3, 4, 5} \\ \cline{2-3}
& [2,3] &  {1, 5, 6, 7} \\ \cline{2-3}
& [4,2] &  {1, 3, 4, 5, 7}  \\ \hline \hline
% --- Clase C3 ---
\multirow{6}{*}{$S_3$} 
& (0,0) &  {1, 2, 4, 5, 6, 7} \\ \cline{2-3}
& (1,4) &  {2, 5, 6} \\ \cline{2-3}
& (2,0) &  {1, 2, 5, 6, 7} \\ \cline{2-3}
& (4,4) &  {1, 2, 4, 7} \\ \cline{2-3}
& [1,4] &  {1, 2, 4, 6} \\ \cline{2-3}
& [3,3] &  {1, 4, 5, 6, 7}  \\ \hline \hline
% --- Clase C4 ---
\multirow{6}{*}{$S_4$} 
& (3,2) &  {2, 3, 5, 6, 7} \\ \cline{2-3}
& [0,3] &  {1, 5, 6, 7} \\ \cline{2-3}
& [1,0] &  {1, 2, 3, 6} \\ \cline{2-3}
& [3,2] &  {1, 2, 3, 6, 7} \\ \cline{2-3}
& [4,3] &  {1, 2, 3, 5} \\ \cline{2-3}
& [4,4] &  {1, 2, 5, 7}  \\ \hline 
\end{tabular}
\end{minipage}
& %\hfill
\begin{minipage}[t]{\linewidth}%{0.48\textwidth}
\vspace{0pt}
\centering
% AQUÍ VA COMPLETA LA SEGUNDA TABLA
\begin{tabular}{|c|c|c|}
\hline
\makecell{\textbf{Color} \\ \textbf{class}} & \textbf{Vertex} & \makecell{\textbf{Neighboring} \\ \textbf{Colors}} \\ \hline\hline
% --- Clase C5 ---
\multirow{6}{*}{$S_5$} 
& (0,3) &  {1, 2, 3, 4, 6} \\ \cline{2-3}
& (1,3) &  {2, 3, 4, 6, 7} \\ \cline{2-3}
& (2,4) &  {1, 2, 3, 7} \\ \cline{2-3}
& (3,0) &  {1, 2, 4, 6, 7} \\ \cline{2-3}
& [2,2] &  {1, 2, 3, 6, 7} \\ \cline{2-3}
& [4,0] &  {1, 2, 3, 4, 7}\\ \hline \hline
% --- Clase C6 ---
\multirow{8}{*}{$S_6$} 
& (1,0) &  {1, 2, 3, 4} \\ \cline{2-3}
& (3,3) &  {1, 4, 5, 7} \\ \cline{2-3}
& [0,1] &  {1, 2, 4} \\ \cline{2-3}
& [0,2] &  {1, 2, 4, 7} \\ \cline{2-3}
& [1,3] &  {1, 2, 3, 4, 5, 7} \\ \cline{2-3}
& [2,4] &  {1, 5, 7} \\ \cline{2-3}
& [3,0] &  {2, 3, 4, 5, 7} \\ \cline{2-3}
& [3,1] &  {1, 2, 3, 5, 7}   \\ \hline \hline
% --- Clase C7 ---
\multirow{7}{*}{$S_7$} 
& (2,3) &  {1, 4, 5, 6} \\ \cline{2-3}
& (3,4) &  {1, 2, 5, 6} \\ \cline{2-3}
& (4,0) &  {1, 3, 4, 5} \\ \cline{2-3}
& (4,2) &  {1, 6} \\ \cline{2-3}
& [2,0] &  {1, 2, 3, 5} \\ \cline{2-3}
& [2,1] &  {2, 3, 4, 5, 6} \\ \cline{2-3}
& [3,4] &  {1, 2, 3, 4, 6} \\ \hline 
\end{tabular}
\end{minipage}
\end{tabular*}
\end{table}

\section{Moore-cages of girth 6}\label{section: girth 6}

In this section, we study colorings of the incidence graph (also known as the Levi graph) of a projective plane, which is a Moore-cage of girth $6$. %We use the algebraic description of this graph given in the introduction. Recall that it is a $(q+1,6)$-Moore cage of order $2(q^2+q+1)$ and  diameter $3$.
In the sequel, we give an algebraic description of the projective planes $PG(2; q)$ using the Galois field of order $q$, denoted by $\mathbb{F}_q$:

Let $q$ be a prime power, and take $\mathbb{F}_q$ the Galois field of order $q$, the  
lines of $PG(2;q)$ are denoted by $L_i$ for $i \in \mathbb{F}_q \cup \{ \infty \}$, and $[m, b]$, for $m,  b \in \mathbb{F}_q$. The points of $PG(2;q)$ are denoted by $P_i$ for $i \in \mathbb{F}_q \cup \{ \infty \}$, and $(x,y)$, for $x,  y \in \mathbb{F}_q$.

The line $L_\infty$ contains the points $P_i$, $i \in \mathbb{F}_q \cup \{ \infty \}$.
The line $L_i$, $i \in \mathbb{F}_q$ contains the point $P_\infty$ and the points $(i, j)$, $j \in \mathbb{F}_q$.
The line $[m, b]$ contains the point $P_m$ and all points $(x, y)$, $x, y \in \mathbb{F}_q$ such that $y = mx + b$.

%\subsection{The incidence graph of the projective plane on the Galois field:}

The projective plane $PG(2; q)$ has an incidence graph associated that we denote by $G_q$. Each line and point has a unique associated vertex $v \in V(G_q) $. 
Similarly, $uv \in E(G_q)$ if and only if  their associated line and point are incident in  $PG(2; q)$. For an easy reading, we may refer to ``line $[m,b]$'' (point $(x,y)$) instead of ``vertex associated to the line $[m,b]$'' (point $(x,y)$). Note that $G_q$ has order $2q^2 + 2q + 2$, diameter 3 and girth 6.

\subsection{Bounds for incidence graphs of projective planes}\label{bounds}

We begin this section by giving a lower bound for the neighbor-locating chromatic number of incidence graphs of projective planes in terms of the order of the projective plane.

The following lemma is a consequence of the two-family case of Kleitman’s Theorem \cite{Kleitman1966}.

\begin{lemma}\label{Kleitman}
Let $X$ be a set of cardinality $m\ge 2$ and let $\mathcal A,\mathcal B\subseteq 2^X$ be two disjoint intersecting families. Then
$|\mathcal A|+|\mathcal B|\leq 3\cdot 2^{m-2}$.
\end{lemma}

Let $\Pi=\{S_1,\ldots,S_k\}$ be a coloring. We denote by
$N_\Pi(v)$ the set of colors in the neighborhood of $v$, namely $N_\Pi(v)=\{j\in \{1,\ldots,k\}\mid N(v)\cap S_j\neq\emptyset \}$. For instance, in Figure~\ref{fig:Petersen}, we indicate $N_\Pi(v)$ in braces next to each vertex $v$.

\begin{theorem}\label{cota}
Let $G$ be the incidence graph of a projective plane of order $q$ and let $k\ge 3$. If
$$
q>\frac{\sqrt{3k2^{k-2}-3}-1}{2},
$$
then $\chi_{\stackrel{}{NL}}(G)\ge k+1$.
\end{theorem}
\begin{proof}
Suppose that $\chi_{\stackrel{}{NL}}(G)\le k$ and let $\Pi=\{S_1,\ldots,S_t\}$ be a neighbor-locating coloring with $t\le k$. 
Since $G$ is connected and bipartite, it follows that in every proper $2$-coloring of $G$, all  points have one color and all  lines have the other color. Thus, all points have the same set of neighboring colors. Therefore, a proper 2-coloring cannot be neighbor locating. Therefore $t\geq3$.

%For each vertex $v\in V(G)$, let $N_\Pi(v)=\{\Pi(u) \mid u\in N(v)\}$. 
For $i\in \{1,\dots, t\}$, let $P_i$ and $L_i$ be the sets of points and lines with color $i$. Set $\mathcal A_i=\{N_\Pi(p)\mid p\in P_i\}$, and  $\mathcal B_i=\{N_\Pi(\ell)\mid \ell\in L_i\}$.

Since all vertices in $P_i\cup L_i$ have color $i$ and $\Pi$ is neighbor-locating, the sets $N_\Pi(v)$ are distinct for every $v\in P_i\cup L_i$. In particular, no set in $\mathcal A_i$ is repeated, no set in $\mathcal B_i$ is repeated, and no set is in both families. Hence $\mathcal A_i\cap\mathcal B_i=\emptyset$, $|\mathcal A_i|=|P_i|$, and $|\mathcal B_i|=|L_i|$. 
Let $p,p'\in P_i$. Since $p$ and $p'$ determine a unique line $\ell$, it follows that $\Pi(\ell)\in N_\Pi(p)\cap N_\Pi(p')$. Hence, $A_i$ is an intersecting family. Similarly, $B_i$ is an intersecting family. 
%Any two points lie on a common line, and any two lines meet at a point. Therefore, $\mathcal A_i$ and $\mathcal B_i$ are intersecting families.
Moreover, since $\Pi$ is proper, no vertex of color $i$ has a neighbor of color $i$. Therefore, every set in $\mathcal A_i$ and every set in $\mathcal B_i$ is a subset of $\{1,\dots ,t\}\setminus\{i\}$. Applying Lemma \ref{Kleitman} with $X=\{1,\dots, t\}\setminus\{i\}$, we obtain $|P_i|+|L_i|=|\mathcal A_i|+|\mathcal B_i|\le 3\cdot 2^{t-3}$.

Summing this inequality over all colors gives
$|V(G)|=\sum_{i=1}^t(|P_i|+|L_i|)\le 3t2^{t-3}\le 3k2^{k-3}$.
Since $G$ has $2(q^2+q+1)$ vertices, we have that
$2(q^2+q+1)\le 3k2^{k-3}$, equivalently,
$q^2+q+1\le 3k2^{k-4}$. Solving this quadratic inequality in $q$ gives
$$
q\le \frac{\sqrt{3k2^{k-2}-3}-1}{2},
$$
contrary to the hypothesis. Hence $G$ has no neighbor-locating coloring with at most $k$ colors, and so $\chi_{\stackrel{}{NL}}(G)\ge k+1$.
\end{proof}

We also prove the following:

\begin{lemma}\label{intersectingcodes}
Let $\Pi$ be a locating coloring of the incidence graph of a projective plane. For each color class $S_i$, the sets $N_\Pi(u)$, $u\in S_i\cap\mathcal P$, are distinct and pairwise intersecting. If their union contains at most $m$ colors, $m\ge 1$, then $|S_i\cap\mathcal P|\le 2^{m-1}$. The same holds for lines.
\end{lemma}
\begin{proof}
Let $u,v\in S_i\cap\mathcal P$ be distinct. For $j\ne i$, the distance from either point to $S_j$ is 1 if it has a neighbor in $S_j$, and otherwise is 2 if $S_j$ contains a point and 3 if it contains only lines. Thus, if $N_\Pi(u)=N_\Pi(v)$, then $u$ and $v$ have the same color code, a contradiction. The line through $u$ and $v$ has a color in $N_\Pi(u)\cap N_\Pi(v)$. Hence, these sets are pairwise intersecting. Since they use at most $m$ colors, at most one set from each of the $2^{m-1}$ complementary pairs can occur. Therefore, $|S_i\cap\mathcal P|\le 2^{m-1}$. The proof for lines is the same.
\end{proof}

In \cite{ChFNSS0}, the gaps between $\chi_{\stackrel{}{L}}(G)$ and $\chi_{\stackrel{}{NL}}(G)$  are studied. It is shown that, for $p,q$ with $2<p\leq q$, there exists a graph $G$ such that $\chi_{\stackrel{}{L}}(G)=p$ and $\chi_{\stackrel{}{NL}}(G)=q$. Next, we show that these two parameters have a stronger relation for the incidence graphs of projective planes.

\begin{theorem}\label{upper}
Let $G$ be the incidence graph of a projective plane. Then
$$
\chi_{\stackrel{}{L}}(G)\le \chi_{\stackrel{}{NL}}(G)\le 2\chi_{\stackrel{}{L}}(G)-1.
$$
\end{theorem}
\begin{proof}
The first inequality follows because every neighbor-locating coloring is a locating coloring. We prove the upper bound. Let $k=\chi_{\stackrel{}{L}}(G)$, and let $\Pi$ be a locating $k$-coloring of $G$ with color classes $S_1,\ldots,S_k$. Let $\mathcal P$ and $\mathcal L$ be the sets of points and lines of the projective plane, hence $V(G)=\mathcal P\cup\mathcal L$. %For a vertex $v$, define $N_\Pi(v)=\{j\mid S_j\cap N(v)\neq\emptyset\}$.
By Lemma~\ref{intersectingcodes}, if $u$ and $v$ are distinct points in $S_i$, then $N_\Pi(u)\ne N_\Pi(v)$. The same holds for lines.

We call a color class $S_i$ \emph{bad} if there are $u\in S_i\cap\mathcal P$ and $v\in S_i\cap\mathcal L$ such that $N_\Pi(u)=N_\Pi(v)$. By the previous observation, $\Pi$ is neighbor-locating if and only if it has no bad color classes. Let $b$ be the number of bad color classes. We claim that $b\le k-1$. Suppose that all color classes are bad. Then every color class contains at least one point and at least one line. Choose a bad class $S_i$, and let $u\in S_i\cap\mathcal P$ and $v\in S_i\cap\mathcal L$ such that $N_\Pi(u)=N_\Pi(v)$. We show that $u$ and $v$ have the same color code. Clearly, $d(u,S_i)=d(v,S_i)=0$. If $j\neq i$ and $j\in N_\Pi(u)=N_\Pi(v)$, then $d(u,S_j)=d(v,S_j)=1$. If $j\neq i$ and $j\notin N_\Pi(u)=N_\Pi(v)$, then $S_j$ contains both a point and a line. Also, neither $u$ nor $v$ has a neighbor in $S_j$. Therefore, $d(u,S_j)=d(v,S_j)=2$. Hence $u$ and $v$ have the same color code, contradicting that $\Pi$ is locating. Thus, $b\le k-1$. The same argument shows that if every color class contains both a point and a line, then $\Pi$ has no bad color classes.

We define a coloring $\Pi'$ from $\Pi$. Each bad class $S_i$ is replaced by the two classes $S_i\cap\mathcal P$ and $S_i\cap\mathcal L$, and the other classes stay the same. Since $\Pi'$ is a refinement of the proper coloring $\Pi$, it is proper. Moreover, $\Pi'$ uses $k+b$ colors, and hence at most $2k-1$ colors.

It remains to prove that $\Pi'$ is neighbor-locating. Let $x$ and $y$ be two distinct vertices with the same color in $\Pi'$. If their color class comes from a class of $\Pi$ which was not split, then $N_\Pi(x)\neq N_\Pi(y)$. For vertices in the same part, this follows from the first paragraph, and for one point and one line, it follows from the fact that the original class is not bad.
If their color class comes from a class of $\Pi$ which was split, then $x$ and $y$ are both in $\mathcal P$ or both in $\mathcal L$, and again $N_\Pi(x)\neq N_\Pi(y)$.

Since $\Pi'$ is obtained from $\Pi$ only by splitting color classes, $N_\Pi(x)\neq N_\Pi(y)$ implies $N_{\Pi'}(x)\neq N_{\Pi'}(y)$. Indeed, choose $j$ that belongs to exactly one of $N_\Pi(x)$ and $N_\Pi(y)$. If $S_j$ is not split, it still distinguishes $x$ and $y$. If $S_j$ is split, one of the new classes contains a neighbor of exactly one of $x$ and $y$. Hence $\Pi'$ is a neighbor-locating coloring. Therefore $G$ has a neighbor-locating coloring with at most $k+b\le 2k-1$ colors. Since $k=\chi_{\stackrel{}{L}}(G)$, we obtain $\chi_{\stackrel{}{NL}}(G)\le 2\chi_{\stackrel{}{L}}(G)-1$.
\end{proof}

The proof of Theorem~\ref{upper}  gives the following sufficient condition for the equality for $\chi_{\stackrel{}{L}}(G)=\chi_{\stackrel{}{NL}}(G)$.

\begin{corollary}
\label{corollary: XNL=XL}
Let $G$ be the incidence graph of a projective plane. If $G$ has a locating $\chi_{\stackrel{}{L}}(G)$-coloring in which every color class contains both a point and a line, then $\chi_{\stackrel{}{L}}(G)=\chi_{\stackrel{}{NL}}(G)$. 
\end{corollary}
\begin{proof}
Let $\Pi$ be such a coloring. By the proof of Theorem \ref{upper}, $\Pi$ is neighbor-locating. Since $\Pi$ uses $\chi_{\stackrel{}{L}}(G)$ colors, we have $\chi_{\stackrel{}{NL}}(G)\le \chi_{\stackrel{}{L}}(G)$.
The reverse inequality holds because every neighbor-locating coloring is locating. %Therefore, $\chi_{\stackrel{}{L}}(G)=\chi_{\stackrel{}{NL}}(G)$.
\end{proof}

\begin{table}[!t]
\caption{A locating coloring of the Heawood graph $G_2$ which is not an NL-coloring}
\label{tab:G_2}
\centering
%\footnotesize
% Creamos una minipágina del ancho total del texto para que contenga las columnas
\begin{minipage}{\textwidth}
    % --- PRIMERA COLUMNA / MITAD 1 ---
    \centering
    \begin{tabular}{|c|c|c|c|}
% Mitad superior o primera parte de la tabla
\hline
\makecell{\textbf{Color} \\ \textbf{class}} & \textbf{Vertex} & \makecell{\textbf{Color} \\ \textbf{code}} & \makecell{\textbf{Neighboring} \\ \textbf{Colors}} \\ \hline \hline
% --- Clase C1 ---
\multirow{1}{*}{$S_1$} 
&  $P_\infty$  &  (0, 1, 1, 2, 1)  &  {2, 3, 5} 
\\ \hline \hline
% --- Clase C2 ---
\multirow{2}{*}{$S_2$} 
 &  (0, 0)  &  (2, 0, 1, 2, 1)  &  {3, 5} \\ \cline{2-4}
 &  $L_\infty$  &  (1, 0, 1, 1, 2)  &  {1, 3, 4} 
 \\ \hline \hline
% --- Clase C3 ---
\multirow{4}{*}{$S_3$} 
 &  (0, 1)  &  (2, 2, 0, 1, 1)  &  {4, 5} \\ \cline{2-4}
 &  $P_0$  &  (2, 1, 0, 1, 1)  &  {2, 4, 5} \\ \cline{2-4}
 &  [1, 0]  &  (3, 1, 0, 1, 1)  &  {2, 4, 5} \\ \cline{2-4}
 &  $L_1$  &  (1, 2, 0, 1, 1)  &  {1, 4, 5} 
 \\ \hline \hline
 % --- Clase C4 ---
\multirow{3}{*}{$S_4$} 
 &  (1, 0)  &  (2, 2, 1, 0, 1)  &  {3, 5} \\ \cline{2-4}
 &  $P_1$  &  (2, 1, 1, 0, 1)  &  {2, 3, 5} \\ \cline{2-4}
 &  [0, 1]  &  (3, 2, 1, 0, 1)  &  {3, 5} 
 \\ \hline \hline
% --- Clase C5 ---
\multirow{4}{*}{$S_5$} 
&  (1, 1)  &  (2, 2, 1, 1, 0)  &  {3, 4} \\ \cline{2-4}
 &  [0, 0]  &  (3, 1, 1, 1, 0)  &  {2, 3, 4} \\ \cline{2-4}
 &  [1, 1]  &  (3, 2, 1, 1, 0)  &  {3, 4} \\ \cline{2-4}
 &  $L_0$  &  (1, 1, 1, 2, 0)  &  {1, 2, 3} 
 \\ \hline 
\end{tabular}
\end{minipage}
\end{table}

For graphs of diameter $2$, every locating coloring is neighbor-locating \cite{AGHMP2}, and hence $\chi_{\stackrel{}{L}}(G)=\chi_{\stackrel{}{NL}}(G)$. In contrast, incidence graphs of projective planes admit locating colorings that are not neighbor-locating (see Table \ref{tab:G_2} for an example of a locating-coloring that is not a NL-coloring of the Heawood graph $G_2$). Nevertheless, our results suggest that the minimum numbers of colors for these two types of colorings may still be equal.

\begin{conjecture} If $G$ is the incidence graph of a projective plane, then $\chi_{\stackrel{}{L}}(G)=\chi_{\stackrel{}{NL}}(G)$. \end{conjecture}

\subsection{Locating coloring of the incidence graph of a projective plane of order $q$, $q\in \{2,3,4,5\}$}\label{xnl_peques}

Next, we study the locating and neighbor-locating chromatic number of the incidence graph of small projective planes. We determine both parameters for $G_q$ for $q=2,3$. Then, we study these parameters for $G_4$ and $G_5$.

%  { Figura del Grafo G(2,2)
\begin{figure}[!t]
    \centering
    \footnotesize
    \begin{tikzpicture}[x=1.22cm,y=0.8cm]
    \useasboundingbox (-3.3, 2.5) rectangle (8, -5.8);
    % vértice extremo izquierdo
    \node[vertex,label={$P_\infty$}] (L0) at (-3,-1) {};
    % dos vértices izquierdos
\foreach \i/\y/\z in {1/1/0, 2/-3/1}
    \node[vertex, label={$L_{\z}$}] (A\i) at (-2,\y) {};
% cuatro vértices (i,j)
\foreach \i in {0,1}{
    \foreach \j in {0,1}{
        \pgfmathtruncatemacro{\k}{4*\i+2*\j}
        \node[vertex] (P\i\j) at (0,-\k+2)      {};
        \node[above=6pt] at (P\i\j)     {{$(\i,\j)$}};
    }
}
% cuatro vértices [i,j]
\foreach \i in {0,1}{
    \foreach \j in {0,1}{
        \pgfmathtruncatemacro{\k}{4*\i+2*\j}
        \node[vertex] (Q\i\j) at (4,-\k+2)      {};
        \node[above=6pt] at (Q\i\j)     {{$[\i,\j]$}};
    }
}
% dos vértices derechos
\foreach \i/\y/\z in {4/1/0,5/-3/1}
    \node[vertex,label=$P_{\z}$] (B\i) at (6,\y) {};
% vértice extremo derecho
\node[vertex,label=$L_{\infty}$] (R0) at (7,-1) {};
% aristas
\foreach \j in {0,1}{
    \draw[edge] (A1) -- (P0\j);
    \draw[edge] (A2) -- (P1\j);
}
\foreach \j in {0,1}{
    \draw[edge] (B4) -- (Q0\j);
    \draw[edge] (B5) -- (Q1\j);
}
\draw[edge] (L0) -- (A1);
\draw[edge] (L0) -- (A2);
\draw[edge] (R0) -- (B4);
\draw[edge] (R0) -- (B5);
\foreach \j in {0,1}{
    \draw[edge] (P00) -- (Q\j0);
    \draw[edge] (P01) -- (Q\j1);
    \draw[edge] (P10) -- (Q\j\j);
}
\draw[edge] (P11) -- (Q01);
\draw[edge] (P11) -- (Q10);
\draw[edge]
    (L0) to[out=-90,in=-90] (R0);
% colores
\node[] at (P00) {5};
\node[] at (P01) {5};
\node[] at (P10) {5};
\node[] at (P11) {5};
\node[] at (B4) {5};
\node[] at (B5) {4};
\node[] at (L0) {1};
\node[] at (Q00) {4};
\node[] at (Q01) {3};
\node[] at (Q10) {3};
\node[] at (Q11) {1};
\node[] at (A1) {3};
\node[] at (A2) {2};
\node[] at (R0) {2};

% colores vecinos
%\begin{scope}[font=\scriptsize]
\node[right=6pt] at (L0) {\{2,3\}};
\node[below=8pt] at (A1) {\{1,5\}};
\node[below=6pt] at (A2) {\{1,5\}};
\node[below=6pt] at (P00) {\{3,4\}};
\node[below=6pt] at (P01) {\{1,3\}};
\node[below=6pt] at (P10) {\{1,2,4\}};
\node[below=6pt] at (P11) {\{2,3\}};
\node[below=6pt] at (Q00) {\{5\}};
\node[below=6pt] at (Q01) {\{5\}};
\node[below=6pt] at (Q10) {\{4,5\}};
\node[below=6pt] at (Q11) {\{4,5\}};
\node[below=8pt] at (B4) {\{2,3,4\}};
\node[below=6pt] at (B5) {\{1,2,3\}};
\node[left=6pt] at (R0) {\{1,4,5\}};
%\end{scope}
\end{tikzpicture}

    \caption{A 5-NL-coloring of $G_2$}
    \label{fig:G(2,2)}
\end{figure}
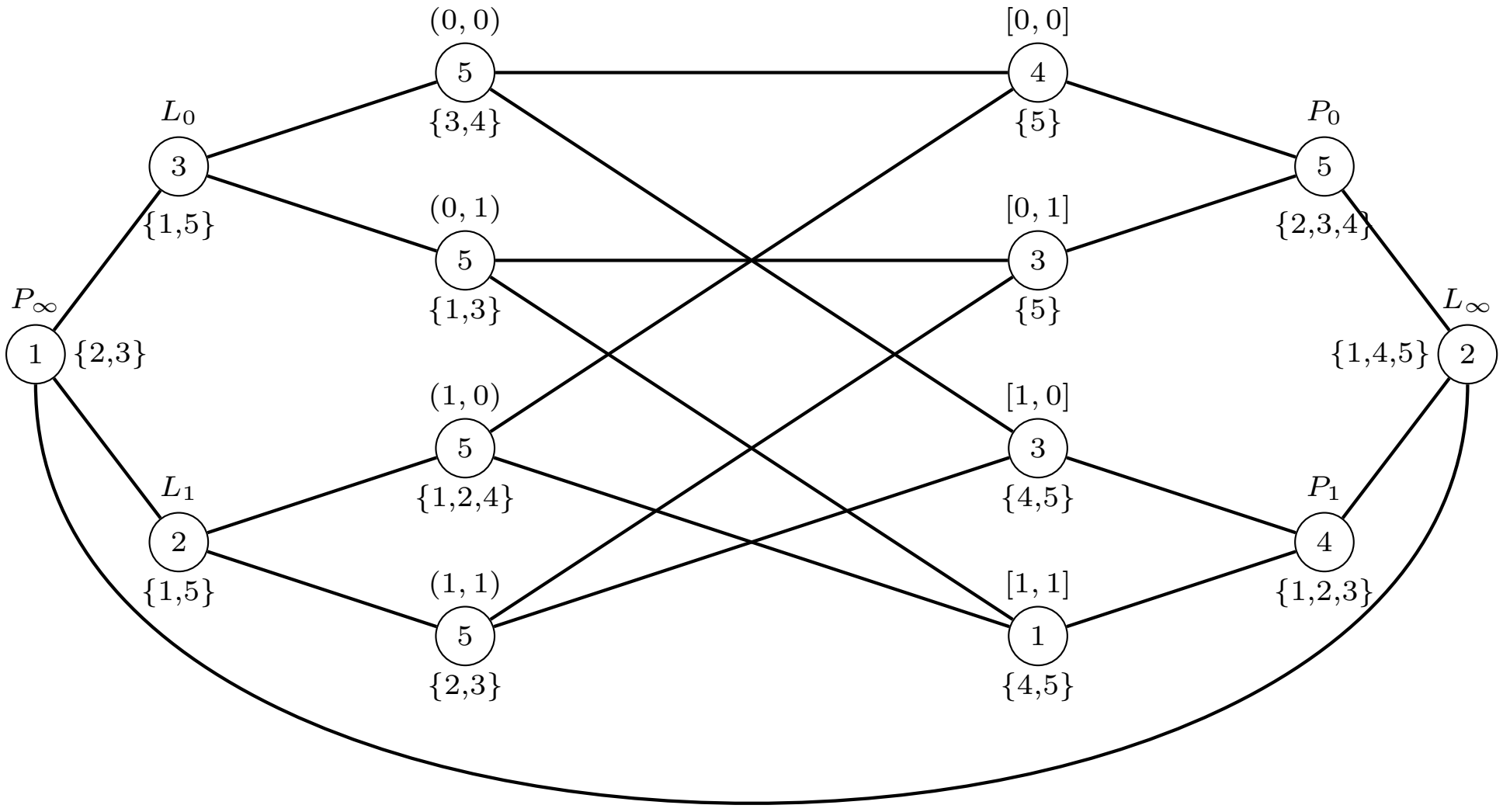
% }

\begin{theorem}
     Let $G_q$ be the incidence graph of a projective plane of order $q$, then $\chi_{\stackrel{}{L}}(G_q)=\chi_{\stackrel{}{NL}}(G_q)=5$ when $q=2,3$.
\end{theorem}
    
\begin{proof}  
In Figures \ref{fig:G(2,2)} and \ref{fig:G(2,3)} we give  5-NL-colorings of $G_2$ and $G_3$, respectively. From these colorings, we conclude that $\chi_{\stackrel{}{L}}(G_q)\le \chi_{\stackrel{}{NL}}(G_q)\le 5$ when $q=2,3$. Moreover, through an exhaustive search using Algorithm~\ref{alg:locating 4} (presented in \ref{appendix A}), it was found that neither \(G_2\) nor \(G_3\) admits a locating 4-coloring,
and thus $4< \chi_{\stackrel{}{L}}(G_q)\leq\chi_{\stackrel{}{NL}}(G_q)$, Hence $\chi_{\stackrel{}{L}}(G_q)= \chi_{\stackrel{}{NL}}(G_q)=5$ for $q\in\{2,3\}$. 
\end{proof}

% { Figura del Grafo G(2,3)
\begin{figure}[!t]
    \centering
    \scriptsize
\begin{tikzpicture}[x=1.1cm,y=1.3cm]
\useasboundingbox (-4,0) rectangle (8.5,-9.8); % Encapsula el tamaño real del grafo
% vértice extremo izquierdo
\node[vertex, label=$P_\infty$] (L0) at (-3.5,-4) {};
% tres vértices izquierdos
\foreach \i/\y/\j in {1/-1/0,2/-4/1,3/-7/2} \node[vertex, label=$L_{\j}$] (A\i) at (-2,\y) {};
% tres vértices derechos
\foreach \i/\y/\j in {4/-1/0,5/-4/1,6/-7/2}
    \node[vertex,label=$P_{\j}$] (B\i) at (6,\y) {};
% vértice extremo derecho
\node[vertex,label=$L_\infty$] (R0) at (7.7,-4) {};

% nueve vértices (i,j)
\foreach \i in {0,1,2}{
    \foreach \j in {0,1,2}{
        \pgfmathtruncatemacro{\k}{3*\i+\j} \node[vertex] (P\i\j) at (0,-\k) {};
        \node[above=4pt] at (P\i\j) {$({\i},{\j})$};
    }
}
% nueve vértices [i,j]
\foreach \i in {0,1,2}{
    \foreach \j in {0,1,2}{
        \pgfmathtruncatemacro{\k}{3*\i+\j} \node[vertex] (Q\i\j) at (4,-\k) {};
        \node[above=6pt] at (Q\i\j) {$[\i,\j]$};
    }
}
% aristas
\foreach \i/\j in {1/4,2/5,3/6}{
\draw[edge] (A\i) -- (L0);
\draw[edge] (B\j) -- (R0);
}
\foreach \h/\i in {1/0,2/1,3/2}{
    \foreach \j in {0,1,2}{
        \draw[edge] (A\h) -- (P\i\j);
    }
}
\foreach \h/\i in {4/0,5/1,6/2}{
    \foreach \j in {0,1,2}{
        \draw[edge] (B\h) -- (Q\i\j);
    }
}
\foreach \i in {0,1,2}{
    \foreach \h in {0,1,2}{
        \foreach \l in {0,1,2}{
            \pgfmathtruncatemacro{\j}{mod(\i*\h+\l,3)}
            \draw[edge] (P\i\j) -- (Q\h\l);
        }
    }
}
\draw[edge] (L0) to[out=-90,in=-90,looseness=1.8] (R0);
% colores
\node[] at (P00) {5};
\node[] at (P01) {5};
\node[] at (P02) {1};
\node[] at (P10) {2};
\node[] at (P11) {3};
\node[] at (P12) {1};
\node[] at (P20) {4};
\node[] at (P21) {2};
\node[] at (P22) {1};
\node[] at (B4) {1};
\node[] at (B5) {3};
\node[] at (B6) {1};
\node[] at (L0) {1};
\node[] at (Q00) {3};
\node[] at (Q01) {4};
\node[] at (Q02) {4};
\node[] at (Q10) {4};
\node[] at (Q11) {2};
\node[] at (Q12) {5};
\node[] at (Q20) {4};
\node[] at (Q21) {3};
\node[] at (Q22) {5};
\node[] at (A1) {4};
\node[] at (A2) {4};
\node[] at (A3) {5};
\node[] at (R0) {2};
% colores vecinos
\node[below right=6pt] at (L0) {\{2,4,5\}};
\node[below=8pt] at (A1) {\{1,5\}};
\node[below=6pt] at (A2) {\{1,2,3\}};
\node[below=6pt] at (A3) {\{1,2,4\}};
\node[below=6pt] at (P00) {\{3,4\}};
\node[below=6pt] at (P01) {\{2,3,4\}};
\node[below=6pt] at (P02) {\{4,5\}};
\node[below=6pt] at (P10) {\{3,4,5\}};
\node[below=6pt] at (P11) {\{4,5\}};
\node[below=6pt] at (P12) {\{2,4\}};
\node[below=6pt] at (P20) {\{2,3,5\}};
\node[below=6pt] at (P21) {\{4,5\}};
\node[below=6pt] at (P22) {\{3,4,5\}};
\node[below=6pt] at (Q00) {\{1,2,4,5\}};
\node[below=6pt] at (Q01) {\{1,2,3,5\}};
\node[below=6pt] at (Q02) {\{1\}};
\node[below=6pt] at (Q10) {\{1,3,5\}};
\node[below=6pt] at (Q11) {\{1,3,4,5\}};
\node[below=6pt] at (Q12) {\{1,2,3\}};
\node[below=6pt] at (Q20) {\{1,2,5\}};
\node[below=6pt] at (Q21) {\{1,2,5\}};
\node[below=6pt] at (Q22) {\{1,3,4\}};
\node[below=8pt] at (B4) {\{2,3,4\}};
\node[below=6pt] at (B5) {\{2,4,5\}};
\node[below=6pt] at (B6) {\{2,3,4,5\}};
\node[below left=6pt] at (R0) {\{1,3\}};

%%$[\{2, 5, 8, 9, 11, 12\}, \{17, 3, 25, 7\}, \{10, 20, 4, 13\}, \{6, 14, 15, 16, 19, 22, 23\}, \{0, 1, 18, 21, 24\}]$
\end{tikzpicture}
    \caption{A 5-NL-coloring of $G_3$}
    \label{fig:G(2,3)}
\end{figure}
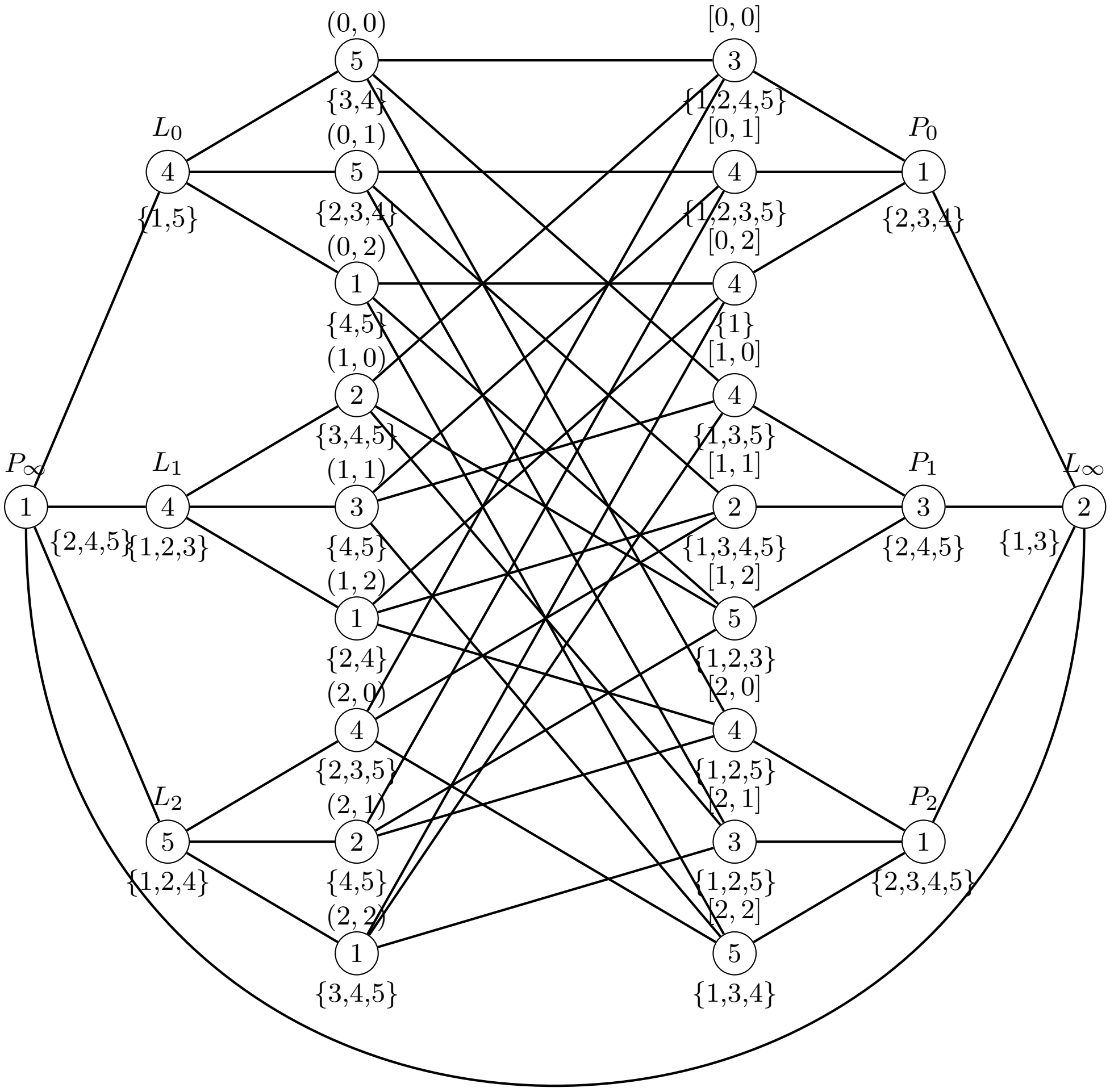
% }

\begin{remark}
   By Theorem \ref{cota}, we have the following lower bounds for $\chi_{\stackrel{}{NL}}(G_4)$ and $\chi_{\stackrel{}{NL}}(G_5)$. 
   \begin{itemize}
       \item If $k=4$, then $4> \frac{\sqrt{3(4)2^{4-2}-3}-1}{2} = \frac{\sqrt{45}-1}{2}$, and thus $\chi_{\stackrel{}{NL}}(G_4)\ge 5$.
       \item And, if $k=5$, then $5>\frac{\sqrt{3(5)2^{5-2}-3}-1}{2} = \frac{\sqrt{117}-1}{2}$, and thus $\chi_{\stackrel{}{NL}}(G_5)\ge 6$.
   \end{itemize} 
\label{remark: lower bounds XNL}
\end{remark}

However, we will show that it is also true that $\chi_{\stackrel{}{L}}(G_4)\ge 5$ and $\chi_{\stackrel{}{L}}(G_5)\ge 6$. 

\begin{proposition}
    Let $G=G_q$ be the incidence graph of a projective plane of order $q$, $q\in\{4,5\}$, then $\chi_{\stackrel{}{L}}(G)>4$.
    \label{proposition q=4}
\end{proposition}
\begin{proof}
Suppose that $G$ has a locating coloring with at most four colors. For each color class $S_i$, the neighbors of its points ($N(S_i\cap \mathcal{P})$) have at most three colors, since none has color $i$. By Lemma \ref{intersectingcodes},
$S_i$ contains at most $2^{3-1}=4$ points. Thus, the plane would have at most $4\cdot 4=16$ points, but it has $q^2+q+1\ge 21$ points for $q\in\{4,5\}$.
\end{proof}

Consider the incidence graph of the projective plane of order 4, denoted by $G_4$, where $\mathbb{F}_4=\{0,1,\alpha, \alpha^2\}$, and $\alpha^2=\alpha +1$. The coloring described in Table \ref{tab:G_4} is a 6-NL-coloring of $G_4$. Then we have the following result.

\FloatBarrier
\begin{table}[!t]
\centering
%\footnotesize
\caption{A 6-NL-coloring of the incidence graph of the projective plane of order 4}
\label{tab:G_4}

\begin{tabular*}{\textwidth}
{@{\extracolsep{\fill}}p{0.49\textwidth}p{0.49\textwidth}@{}}

\begin{minipage}[t]{\linewidth}
\vspace{0pt}
\centering

% PRIMER TABULAR COMPLETO
\begin{tabular}{|c|c|c|}
% Mitad superior o primera parte de la tabla
\hline
\makecell{\textbf{Color} \\ \textbf{class}} & \textbf{Vertex} & \makecell{\textbf{Neighboring} \\ \textbf{Colors}} \\ \hline \hline
%
% --- Clase C1 ---
\multirow{6}{*}{$S_1$} 
& (1,1) &  {3, 4, 5} \\ \cline{2-3}
& $(1,\alpha)$ &  {3, 4, 5, 6} \\ \cline{2-3}
& $(\alpha,0)$ &  {2, 3, 4} \\ \cline{2-3}
& $[\alpha^2,0]$ &  {2, 4, 5, 6} \\ \cline{2-3}
& $L_{\alpha^2}$ &  {2, 3, 4, 6} \\ \cline{2-3}
& $L_\infty$ &  {2, 3, 5} \\ \hline \hline
%
% --- Clase C2 ---
\multirow{8}{*}{$S_2$} 
& (0,1) &  {3, 4} \\ \cline{2-3}
& $(0,\alpha)$ &  {3, 4, 5, 6} \\ \cline{2-3}
& (1,0) &  {3, 4, 5} \\ \cline{2-3}
& $(\alpha^2,0)$ &  {1, 3, 4, 5} \\ \cline{2-3}
& $P_0$ &  {1, 4, 5, 6} \\ \cline{2-3}
& $P_1$ &  {1, 3, 5} \\ \cline{2-3}
& $P_{\alpha^2}$ &  {1, 4, 5} \\ \cline{2-3}
& $L_\alpha$ &  {1, 3, 4, 5, 6}   \\ \hline \hline
%
% --- Clase C3 ---
\multirow{7}{*}{$S_3$} 
& $(\alpha^2,\alpha^2)$ &  {1, 4, 5} \\ \cline{2-3}
& $P_\infty$ &  {1, 2, 4, 5} \\ \cline{2-3}
& [1,1] &  {2, 4, 6} \\ \cline{2-3}
& $[1,\alpha]$ &  {1, 2, 6} \\ \cline{2-3}
& $[1,\alpha^2]$ &  {1, 2, 5, 6} \\ \cline{2-3}
& $[\alpha,1]$ &  {2, 4, 5, 6} \\ \cline{2-3}
& $[\alpha,\alpha^2]$ &  {1, 4, 5, 6}  \\ \hline 
\end{tabular}
\end{minipage}
&
\begin{minipage}[t]{\linewidth}
\vspace{0pt}
\centering

% SEGUNDO TABULAR COMPLETO
\begin{tabular}{|c|c|c|}
\hline
\makecell{\textbf{Color} \\ \textbf{class}} & \textbf{Vertex} & \makecell{\textbf{Neighboring} \\ \textbf{Colors}} \\ \hline\hline
% --- Clase C4 ---
\multirow{8}{*}{$S_4$} 
& $(\alpha,\alpha)$ &  {2, 3, 5, 6} \\ \cline{2-3}
& $(\alpha^2,\alpha)$ &  {1, 3, 6} \\ \cline{2-3}
& [0,0] &  {1, 2, 6} \\ \cline{2-3}
& [0,1] &  {1, 2, 5, 6} \\ \cline{2-3}
& $[\alpha,0]$ &  {1, 5, 6} \\ \cline{2-3}
& $[\alpha,\alpha]$ &  {2, 3, 5} \\ \cline{2-3}
& $[\alpha^2,1]$ &  {1, 2, 3} \\ \cline{2-3}
& $L_0$ &  {2, 3, 6}  \\ \hline \hline
%
% --- Clase C5 ---
\multirow{7}{*}{$S_5$} 
& $(\alpha,1)$ &  {1, 2, 3, 4} \\ \cline{2-3}
& $P_\alpha$ &  {1, 3, 4} \\ \cline{2-3}
& $[0,\alpha^2]$ &  {2, 3, 6} \\ \cline{2-3}
& [1,0] &  {1, 2, 3, 4, 6} \\ \cline{2-3}
& $[\alpha^2,\alpha]$ &  {1, 2, 6} \\ \cline{2-3}
& $[\alpha^2,\alpha^2]$ &  {2, 4, 6} \\ \cline{2-3}
& $L_1$ &  {1, 2, 3, 6} \\ \hline \hline
%
% --- Clase C6 ---
\multirow{6}{*}{$S_6$} 
& (0,0) &  {1, 4, 5} \\ \cline{2-3}
& $(0,\alpha^2)$ &  {3, 4, 5} \\ \cline{2-3}
& $(1,\alpha^2)$ &  {1, 3, 5} \\ \cline{2-3}
& $(\alpha,\alpha^2)$ &  {2, 3, 4, 5} \\ \cline{2-3}
& $(\alpha^2,1)$ &  {1, 3, 4, 5} \\ \cline{2-3}
& $[0,\alpha]$ &  {1, 2, 4}  \\ \hline 
\end{tabular}
\end{minipage}

\end{tabular*}

\end{table}
\begin{proposition}
    $5\le \chi_{\stackrel{}{L}}(G_4) \le \chi_{\stackrel{}{NL}}(G_4) \le 6$. 
\end{proposition}

\begin{table}[!t]
\centering
%\footnotesize
\caption{A 7-NL-coloring of the incidence graph of the projective plane of order 5}
\label{tab:G_5}

\begin{tabular*}{\textwidth}
{@{\extracolsep{\fill}}p{0.49\textwidth}p{0.49\textwidth}@{}}

\begin{minipage}[t]{\linewidth}
\vspace{0pt}
\centering

% PRIMER TABULAR COMPLETO
   \begin{tabular}{|c|c|c|}
% Mitad superior o primera parte de la tabla
\hline
\makecell{\textbf{Color} \\ \textbf{class}} & \textbf{Vertex} & \makecell{\textbf{Neighboring} \\ \textbf{Colors}} \\ \hline \hline

% --- Clase C1 ---
\multirow{8}{*}{$S_1$} 
& (0,0) &  {2, 4, 7} \\ \cline{2-3}
& (3,1) &  {2, 3, 5, 7} \\ \cline{2-3}
& (4,4) &  {5, 7} \\ \cline{2-3}
& $P_4$ &  {2, 5, 7} \\ \cline{2-3}
& [2,2] &  {2, 3, 4, 5, 6} \\ \cline{2-3}
& [2,4] &  {2, 3, 5, 6} \\ \cline{2-3}
& [3,1] &  {2, 3, 4, 5} \\ \cline{2-3}
& $L_2$ &  {2, 4, 5, 6, 7} \\ \hline \hline

% --- Clase C2 ---
\multirow{8}{*}{$S_2$} 
& (2,2) &  {1, 5, 7} \\ \cline{2-3}
& (2,3) &  {1, 7} \\ \cline{2-3}
& (3,3) &  {1, 3, 5, 7} \\ \cline{2-3}
& $P_3$ &  {1, 3, 4, 6, 7} \\ \cline{2-3}
& [1,2] &  {4, 5, 6} \\ \cline{2-3}
& [1,3] &  {1, 3, 4, 5, 7} \\ \cline{2-3}
& [4,2] &  {1, 3, 5, 6, 7} \\ \cline{2-3}
& $L_0$ &  {1, 4, 6} \\ \hline \hline

% --- Clase C3 ---
\multirow{6}{*}{$S_3$} 
& (4,0) &  {1, 4, 5, 6, 7} \\ \cline{2-3}
& (4,2) &  {1, 2, 4, 5, 7} \\ \cline{2-3}
& (4,3) &  {1, 2, 7} \\ \cline{2-3}
& [0,1] &  {1, 4, 5, 6} \\ \cline{2-3}
& [3,4] &  {2, 5, 6, 7} \\ \cline{2-3}
& $L_3$ &  {1, 2, 4, 5, 6}  \\ \hline \hline

% --- Clase C4 ---
\multirow{7}{*}{$S_4$} 
& (0,1) &  {1, 2, 3, 5, 7} \\ \cline{2-3}
& (0,3) &  {2, 6, 7} \\ \cline{2-3}
& (1,4) &  {1, 2, 7} \\ \cline{2-3}
& (2,4) &  {1, 2, 5, 6, 7} \\ \cline{2-3}
& (3,2) &  {3, 5, 6, 7} \\ \cline{2-3}
& [0,0] &  {1, 3, 5, 6, 7} \\ \cline{2-3}
& [3,0] &  {1, 2, 3, 5, 6}  \\ \hline 
\end{tabular}
\end{minipage}
&
\begin{minipage}[t]{\linewidth}
\vspace{0pt}
\centering

% SEGUNDO TABULAR COMPLETO
    \begin{tabular}{|c|c|c|}
\hline
\makecell{\textbf{Color} \\ \textbf{class}} & \textbf{Vertex} & \makecell{\textbf{Neighboring} \\ \textbf{Colors}} \\ \hline\hline

% --- Clase C5 ---
\multirow{9}{*}{$S_5$} 
& (1,1) &  {1, 2, 3, 6, 7} \\ \cline{2-3}
& (2,1) &  {1, 3, 4, 7} \\ \cline{2-3}
& (3,0) &  {1, 2, 3, 4, 7} \\ \cline{2-3}
& (4,1) &  {2, 3, 7} \\ \cline{2-3}
& $P_1$ &  {2, 7} \\ \cline{2-3}
& [0,2] &  {2, 3, 4, 6} \\ \cline{2-3}
& [2,1] &  {1, 4, 6, 7} \\ \cline{2-3}
& [4,1] &  {1, 2, 3, 4, 6} \\ \cline{2-3}
& [4,4] &  {1, 2, 3, 6} \\ \hline \hline

% --- Clase C6 ---
\multirow{10}{*}{$S_6$} 
& (0,2) &  {1, 2, 5, 7} \\ \cline{2-3}
& (0,4) &  {1, 2, 3, 5, 7} \\ \cline{2-3}
& (1,0) &  {4, 5, 7} \\ \cline{2-3}
& (1,2) &  {3, 5, 7} \\ \cline{2-3}
& (1,3) &  {2, 4, 5, 7} \\ \cline{2-3}
& (3,4) &  {2, 3, 4, 7} \\ \cline{2-3}
& $P_0$ &  {3, 4, 5, 7} \\ \cline{2-3}
& $P_2$ &  {1, 5, 7} \\ \cline{2-3}
& $P_\infty$ &  {1, 2, 3, 7} \\ \cline{2-3}
& [3,3] &  {2, 3, 4, 5}  \\ \hline \hline

% --- Clase C7 ---
\multirow{14}{*}{$S_7$} 
& (2,0) &  {1, 2, 3, 4, 5} \\ \cline{2-3}
& [0,3] &  {2, 3, 4, 6} \\ \cline{2-3}
& [0,4] &  {1, 4, 6} \\ \cline{2-3}
& [1,0] &  {1, 2, 5} \\ \cline{2-3}
& [1,1] &  {2, 3, 4, 5, 6} \\ \cline{2-3}
& [1,4] &  {3, 4, 5, 6} \\ \cline{2-3}
& [2,0] &  {1, 3, 4, 6} \\ \cline{2-3}
& [2,3] &  {2, 4, 5, 6} \\ \cline{2-3}
& [3,2] &  {1, 2, 6} \\ \cline{2-3}
& [4,0] &  {1, 2, 4, 5} \\ \cline{2-3}
& [4,3] &  {1, 4, 5, 6} \\ \cline{2-3}
& $L_1$ &  {4, 5, 6} \\ \cline{2-3}
& $L_4$ &  {1, 3, 5, 6} \\ \cline{2-3}
& $L_\infty$ &  {1, 2, 5, 6}  \\ \hline 
\end{tabular}
\end{minipage}
\end{tabular*}
\end{table}

Similarly, for $G_5$, we obtain the following bounds.

\begin{proposition}
    $6\le \chi_{\stackrel{}{L}}(G_5)\le \chi_{\stackrel{}{NL}}(G_5) \le 7$.     
\end{proposition}
\begin{proof}
Table \ref{tab:G_5} gives a 7-NL-coloring of $G_5$, so
$\chi_{\stackrel{}{NL}}(G_5)\le 7$. By Proposition \ref{proposition q=4},
$\chi_{\stackrel{}{L}}(G_5)>4$. Suppose that $\Pi=\{S_1,\ldots,S_5\}$ is a
locating coloring of $G_5$.
If every class contains a point and a line, then $\Pi$ is
neighbor-locating by Corollary \ref{corollary: XNL=XL}. This
contradicts $\chi_{\stackrel{}{NL}}(G_5)\ge 6$ from Theorem \ref{cota} with $k=5$ (see Remark \ref{remark: lower bounds XNL}).
Otherwise, by duality, we may assume that $S_1$ contains only points. Their neighbors have at most four colors, so $|S_1|\le 8$ by
Lemma \ref{intersectingcodes}. For $i\ne 1$, the neighbors of the points in $S_i$ have neither color $1$ nor color $i$. Thus they have at most three colors, and the same lemma gives at most four points in $S_i$. This gives at most $8+4\cdot4=24$ points, but the plane has 31.
\end{proof}

\subsection{Upper bound of  $\chi_{\stackrel{}{NL}}(G_q)$, for any prime power $q$ }\label{cota_superior}

We construct a neighbor-locating coloring of $G_q$ with $2q$ colors for every prime power $q\ge 3$. This coloring uses $2q$ colors and, as any neighbor-locating coloring, it is also a locating coloring for $G_q$. Hence $\chi_{\stackrel{}{L}}(G_q)\leq \chi_{\stackrel{}{NL}}(G_q)\le 2q$. 

Let $G=G_q$ be the incidence graph of a projective plane of order $q$ over $\mathbb{F}_q$, described previously. 
%The coloring $\Gamma\colon V(G)\to \{1,2,\ldots, 2q\}$ proceeds as follows:
The coloring $\Pi=\{S_1,\ldots, S_{2q}\}$ proceeds as follows:

\begin{enumerate}
    \item \textbf{First color class:} Select point $P_\infty$. Give color 1 to every line incident with $P_\infty$ and to line $[0,0]$, which is the line through $P_0$ and all points of the form $(i,0)$, $i\in\mathbb{F}_q$.
    $$S_1=\{L_j\colon j\in\mathbb{F}_q\cup\{\infty\}\}\cup\{[0,0]\}$$
    Note that this color class has size $q+2$.
    
    \item \textbf{Second color class:} Select edge $e_2=L_0(0,0)$.  
    Give color 2 to all points on $L_0$ except $(0,0)$, and to all lines incident with $(0,0)$ except $L_0$ and $[0,0]$. Namely $$S_2=\{[i,0]\colon i\in\mathbb{F}_q^*\}\cup\{(0,j)\colon j\in \mathbb{F}_q^*\}\cup\{P_\infty\}.$$     
    Note that this color class has size $2q-1$ as it contains $q-1$ lines and $q$ points.
     
    \item \textbf{$r$th color class ($3\leq r\le q$):} Select edge $e_r=L_{r-2}(r-2,0)$. Give color $r$ to all lines incident with $(r-2,0)$ except $L_{r-2}$ and $[0,0]$, and to all points on $L_{r-2}$ except $(r-2,0)$ and $P_{\infty}$. Hence, 
    %%% Creo que eso no $$S_r=\{[i,(N(r-2,0)\cap N(P_{i}))]\colon i\in\mathbb{F}_q^*\}\cup\{(r-2,j)\colon j\in \mathbb{Z}_q^*\}.$$
    $$S_r=\{[i,j]\in N(r-2,0)\cap N(P_{i})\colon i, j\in\mathbb{F}_q^*\}\cup\{(r-2,j)\colon j\in \mathbb{Z}_q^*\}.$$

\begin{remark}\label{4-cycle}
Notice that we have that $|N(r-2,0)\cap N(P_{i})|=1$ for any $i\in\mathbb{F}_q$ and $2\leq r \leq q+1$. 

Moreover, as $N(k,0)\cap N(t,0)=\{[0,0]\}$ for any distinct $k,t\in \mathbb{F}_q $, it follows that $N(k,0)\cap N(t,0)\cap N(P_i)=\emptyset$ for all $i\in \mathbb{F}_q^*$, as otherwise a $4$-cycle arises. 
\end{remark}

We will use Remark \ref{4-cycle} several times throughout this proof.

    Note that this color class has size $2q-2$ as it has $q-1$ lines, by Remark \ref{4-cycle}, and $q-1$ points.
    
    \item \textbf{$(q+1)$th color class:}
    Select edge $e_{q+1}=L_{q-1}(q-1,0)$. Give color $q+1$ to all lines incident with $(q-1,0)$ except $L_{q-1}$ and $[0,0]$, to all points on $L_{q-1}$ except $(q-1,0)$  and $P_{\infty}$, and to the intersection point of all lines of the form $[0,i]$, $i\in\mathbb{Z}_q$, namely $P_0$.  Thus,
    %$$S_{q+1}=\{[i,-(q-1)i]\colon i\in\mathbb{Z}_q^*\}\cup\{(q-1,j)\colon j\in \mathbb{Z}_q^*\}\cup\{P_0\}.$$
    $$S_{q+1}=\{[i,j]\in N(q-1,0)\cap N(P_{i})\colon i, j\in\mathbb{F}_q^*\}\cup\{(q-1,j)\colon j\in \mathbb{Z}_q^*\}\cup\{P_0\}.$$
    Note that this color class has size $2q-1$ as it has $q-1$ lines, by Remark \ref{4-cycle}, and $q$ points.
    
    \item \textbf{$(q+2)$th color class:} Select edge $e_{q+2}=[0,0]P_0$ and give color $q+2$ to all points in $[0,0]$ except $P_0$, to the line $[0,1]$ which is incident to $P_0$, and to the point $P_1$. In this way,
    $$S_{q+2}=\{(i,0)\colon i\in\mathbb{Z}_q\}\cup\{P_1,[0,1]\}.$$
    This color class has size $q+2$.

    %\item \textbf{$r$th color class ($q+3\le r\le 2q+1$):} 
    %Color the points $P_{r-q-2}$ and $(r-q-2,0)$, and the line $[0,r-q-2]$ with color $r$. Thus, $$S_{r}=\{P_{r-q-2}, (r-q-2,0)\}\cup\{[0,r-q-2]\}.$$
    %This color class has 3 elements. 
    \item \textbf{$r$th color class ($q+3\le r\le 2q$):} 
    Give color $r$ to the point $P_{r-q-1}$ and to the line $[0,r-q-1]$. Thus, $$S_{r}=\{P_{r-q-1},[0,r-q-1]\}.$$
    This color class has 2 elements. 

\end{enumerate}

\begin{proposition}
    The coloring $\Pi$ is a proper coloring in $G$.
\end{proposition}
\begin{proof}
First, we prove that each color class is a stable set. Recall that $G$ is a bipartite graph with partite sets $\mathcal{P}$ and $\mathcal{L}$, so each subset of these sets is an independent set of vertices. So, for each color class $S_i$ with $1\le i \le 2q$, we only need to prove that if a point and a line belong to $S_i$, then they are not incident in $PG(2,q)$. Moreover, for $2\le r\le q+2$, a point and a line in $S_r$, each adjacent to an end of the edge $e_r$, cannot be neighbors as $G$ has no cycle of length 4. So, the pairs of points and lines to be reviewed decrease significantly.
From the above, $S_r$ is a stable set for each $r$, $1\le r\le q$. %, as $S_1\subset \mathcal{L}$, and $S_r\subset N(L_{r-2})\cup N((r-2,0))$ where $e_2=L_0(0,0)$.

In $S_{q+1}$, the point $P_0$ is not adjacent to any line in $[i,j]\in N(q-1,0)\cap N(P_i)$, $i\in\mathbb{Z}_q^*$, by the incidence relation on $PG(2,q)$. 
In $S_{q+2}$, the point $P_1$ is not adjacent to the line $[0,1]$, by the incidence relation on $PG(2,q)$. 
And, in $S_r$, $q+3\le r\le 2q$, the line $[0,r-q-1]$ is not incident with point $P_{r-q-1}$, by the incidence relation on $PG(2,q)$. Hence, $S_r$ is a stable set for each $r$, $q+1\le r\le 2q$.

Now, we prove that $V(G)\subseteq \bigcup_{i=1}^{2q} S_i$.
Thanks to the definition of the color classes we know:
\begin{itemize}
    \item The points $P_\infty$, $P_0$ and $P_1$ are in the color classes $S_2$, $S_{q+1}$ and $S_{q+2}$, respectively, and the point $P_i$ is in $S_{i+q+1}$, for each $i\in \mathbb{Z}_q\setminus\{0,1\}$.
    \item The line $L_\infty$ and the lines $L_j$, $j\in \mathbb{Z}_q$, are all in $S_1$.
    \item The line $[0,0]$ is in $S_1$, the line $[i,0]$ belongs to $S_2$, for each $i\in \mathbb{Z}_q^*$, the line $[0,1]$ is in $S_{q+2}$, and the line $[0,j]$ is in $S_{j+q+1}$, for each $j\in \mathbb{Z}_q\setminus\{0,1\}$.
    \item The point $(i,0)$ belongs to $S_{q+2}$, for each $ i\in \mathbb{Z}_q$, and the point $(0,j)$ is in $S_2$ for each $j\in \mathbb{Z}_q^*$.
    \item The point $(i,j)$ with $i\ne 0$ and $j\ne 0$, belongs to $S_{i+2}$ for each $i,j \in \mathbb{Z}_q^*$.
    \item For a line $[i,j]$ with $i\ne 0$ and $j\ne 0$, it suffices to show that $[i,j]\in N(r-2,0)\cap N(P_i)\subset S_r$ for some $3\le r\le q+1$.  
    Remark \ref{4-cycle}, combined with the existence of $q-1$ distinct values for $r$, implies that for each $i\in \mathbb{F}_q^*$, the intersections $N(r-2,0)\cap N(P_i)$ yield distinct singletons of the form $\{[i,j]\}$ for $j \in \mathbb{F}_q^*$. Thus, every line \([i,j]\) belongs to \(S_{r}\) for some \(3 \le r \le q+1\).
\end{itemize}

Finally, let us compare the cardinalities of both sets 
\[
2(q^2+q+1)=|V(G)|\le\left|\bigcup_{r=1}^{2q} S_r\right|\le \sum_{r=1}^{2q} |S_r|,
\]
and
\begin{align*}
     \sum_{r=1}^{2q} |S_r|
    &=(q+2)+(2q-1)+(q-2)(2q-2)+(2q-1)+(q+2)+(q-2)2\\
    &=2q^2+2q+2.
\end{align*}

This implies that $\left|\bigcup_{r=1}^{2q} S_r\right| = \sum_{r=1}^{2q} |S_r|$, and thus $S_r\cap S_s=\emptyset$ whenever $r\neq s$. Hence, we conclude that $\Pi$ is a proper coloring.
\end{proof}

\begin{proposition}
    The coloring $\Pi$ is  locating and neighbor-locating.
\end{proposition}
\begin{proof}
    To prove that $\Pi$ is locating and neighbor-locating, we will see that for every pair of distinct vertices $u$ and $v$ in the same  color class of $\Pi$, there exists a color class $S_i$ such that  $d(u,S_i)=1$ and $d(v,S_i)\neq 1$, or viceversa.
    Let $u$ and $v$ be two vertices in the same color class, we proceed by cases:
    \begin{Case}
        \case $\{u,v\}\subset S_1=\{L_j\colon j\in\mathbb{Z}_q\}\cup\{L_\infty, [0,0]\}$.\\
        Notice that $d(L_\infty, S_i)=1$ if and only if $i\in\{2\}\cup\{t\colon q+1\le t\le 2q\}$, $d([0,0],S_i)=1$ if and only if $i\in\{q+1,q+2\}$, and $d(L_j,S_i)=1$ if and only if $i\in\{2, q+2, j+2\}$. Hence, no two vertices in $S_1$ have the same entries equal to 1 in their color codes.
        
        \case $\{u,v\}\subset S_2=\{[i,0]\colon i\in\mathbb{Z}_q^*\}\cup\{(0,j)\colon j\in \mathbb{Z}_q^*\}\cup\{P_\infty\}.$\\
        We know that $d(P_\infty, S_i)=1$ if and only if $i=1$, and $d((0,j), S_i)=1$ if and only if $i\in\{1,j+q+1\}\cup\{t\colon 3\le t\le q+1\}$.
        Moreover,
        $d([j,0], S_i)=1$ if and only if $i\in\{q+2,j+q+1\}\cup\{t\colon 3\le t\le q+1\}$. Hence, no two vertices in $S_2$ have the same entries equal to 1 in their color codes.
        
        \case $\{u,v\}\subset S_r=\{[i,j]\in N(r-2,0)\cap N(P_{i})\colon i, j\in\mathbb{F}_q^*\}\cup\{(r-2,j)\colon j\in \mathbb{Z}_q^*\}$, $3\le r\le q$. %% $u, v \in S_r=\{[j,-(r-2)j]\colon j\in\mathbb{Z}_q^*\}\cup\{(r-2,j)\colon j\in \mathbb{Z}_q^*\}$, $3\le r\le q$.\\
        The lines through $(r-2,j)$ consist of $L_{r-2}$, $[0,j]$, with colors 1 and $j+q+1$ respectively, as well as those of the form 
        $[m_j,b_j]$ with $m_j\in \mathbb{F}_q^*$ and $b_j\in \mathbb{F}_q$. Each line $[m_j,b_j]$ is the unique vertex in $N(r-2,j)\cap N(i,0)$ for some $i\in \mathbb{F}_q\setminus\{r-2\}$. Since all lines $[m,b]$ through $(i,0)$ with $m\neq 0$ have color $i+2$, the colors of these  $q-1$ lines span $\{2, 3, \ldots, q+1\}\setminus \{r\}$. Moreover, a similar argument to Remark~\ref{4-cycle} ensures that the intersections $N(r-2,j)\cap N(i,0)$ are all distinct singletons. Hence, $d((r-2,j), S_i)=1$ if and only if $i\in\{1,j+q+1\}\cup\{t\colon 2\le t\le q+1, t\neq r\}$.

        Now, the points lying on $[i,j]$, where $\{[i,j]\}=N(r-2,0)\cap N(P_i)$ with $i,j\in \mathbb{F}_q^*$, are $P_i$ and $(r-2,0)$, which are colored $i+q+1$ and $q+2$ respectively, alongside points of the form $(x_{ij},y_{ij})$ with $x_{ij}, y_{ij}\in \mathbb{F}_q$. Where every point $(x_{ij},y_{ij})$ is the unique vertex in $N([i,j])\cap N(L_h)$ for some $h\in \mathbb{F}_q\setminus\{r-2\}$. 
        As all points $(x,y)$ through $L_h$ with $y\neq 0$ have color $h+2$, the colors of these  $q-1$ points span $\{2, 3, \ldots, q+1\}\setminus \{r\}$. Moreover, a similar argument to Remark~\ref{4-cycle} guarantees that the intersections $N([i,j])\cap N(L_h)$ are all distinct singletons. Thus, $d([i,j], S_l)=1$ if and only if $l\in\{q+2,i+q+1\}\cup\{t\colon 2\le t\le q+1, t\neq r\}$.

        From the above, we conclude that no pair of vertices in $S_r$, $3\le r\le q$, have the same entries equal to 1 in their color codes.

        \case $\{u,v\}\subset S_{q+1}=\{[i,j]\in N(q-1,0)\cap N(P_{i})\colon i, j\in\mathbb{F}_q^*\}\cup\{(q-1,j)\colon j\in \mathbb{Z}_q^*\}\cup\{P_0\}.$. The point $P_0$ is in the lines $L_\infty$ and $[0,0]$, which belong to $S_1$. Also, for each  $j\in\mathbb{Z}_q^*$, $P_0$ is in the line $[0,j]$, which belongs to $S_{j+q+1}$. So, $d(P_0,S_i)=1$ if and only if $i\in\{1\}\cup\{t\colon q+2\le t \le 2q\}$.

        Moreover, a similar argument to the one used in the previous case asserts that  $d((q-1,j),S_i)=1$ if and only if $i\in\{1,j+q+1\}\cup\{t\colon 2\le t\le q\}$,         
        and $d([i,j],S_l)=1$, where $\{[i,j]\}=N(q-1,0)\cap N(P_i)$ with $i,j\in \mathbb{F}_q^*$, if and only if $l\in\{q+2,i+q+1\}\cup\{t\colon 2\le t\le q\}$.

        Hence, no pair of vertices in $S_{q+1}$ have the same entries equal to 1 in their color codes.

        \case $\{u,v\}\subset S_{q+2}=\{(i,0)\colon i\in\mathbb{Z}_q\}\cup\{P_1,[0,1]\}$.
        The point $P_1$ belongs to line $L_\infty$ which has color 1. Also, $P_1$ is the intersection point of all lines $[1,j]$, $j\in\mathbb{Z}_q$. By definition of the color classes and Remark \ref{4-cycle}, no two of these lines have the same color and all of them belong to $\bigcup_{i=2}^{q+1} S_i$, so $d(P_1,S_i)=1$ if and only if $i\in\{t\colon 1\le t \le q+1\}$.

        The line $[0,1]$ contains the point $P_0$ which has color $q+1$, and it also contains every point of the form $(j,1)$, $j\in\mathbb{Z}_q$, where $(j,1)\in S_{j+2}$. Thus, $d([0,1],S_i)=1$ if and only if $i\in\{t\colon 2\le t \le q+1\}$.

        For each $j\in\mathbb{Z}_q$, the lines through the point $(j,0)$ are $L_j$ and $[0,0]$ which belong to $S_1$, and those of the form $[m,b]$ with $m\in\mathbb{Z}_q^*$ satisfying $\{[m,b]\}=N((j,0))\cap N(P_m)$, these belong to $S_{j+2}$. Then, $d((j,0),S_i)=1$ if and only if $i\in\{1,j+2\}$.

        Thus, no pair of vertices in $S_{q+2}$ have the same entries equal to 1 in their color codes.
        
        \case $\{u,v\}\subset S_r=\{P_{r-q-1},[0,r-q-1]\}$, $q+3\le r\le 2q$.\\
        The lines through $P_{r-q-1}$ are $L_\infty$ which has color 1, and those of the form $[r-q-1,j]$, $j\in\mathbb{Z}_q$.
        By the definition of the color classes, no two of these lines have the same color and all belong to $\bigcup_{i=2}^{q+1} S_i$, so $d(P_{r-q-1},S_i)=1$ if and only if $i\in\{t\colon 1\le t \le q+1\}$.
        
        Now, the points in $[0,r-q-1]$ are $P_0$, and those of the form $(j,r-q-1)$ with $j\in \mathbb{Z}_q$. Furthermore, $P_0\in S_{q+1}$, $(0,r-q-1)\in S_2$, and $(j,r-q-1)\in S_{j+2}$, for each $j$. Then,
        $d([0,r-q-1],S_i)=1$ if and only if $i\in \{t\colon 2\le t\le q+1\}$.

        Henceforth, for each $r$, $q+3\le r\le 2q$, the only two vertices in $S_r$ have different entries equal to 1 in their color codes.

    \end{Case}
\end{proof}

\begin{theorem}
    Let $G=G_q$ be the incidence graph of a projective plane of order $q\le 3$ over $\mathbb{F}_q$.  Then $\chi_{\stackrel{}{L}}(G)\le \chi_{\stackrel{}{NL}}(G)\le 2q$.
\end{theorem}

\section{Conclusions and open problems}\label{open_problems}

Table \ref{tab:placeholder} summarizes the locating and NL-chromatic numbers of known Moore cages. This paper has focused on the study of these parameters in the incidence graphs of projective planes of order $q$.

\begin{table}[!t]
\caption{Known locating and NL chromatic numbers of Moore cages. The results marked with an asterisk are those proved in this paper.}
    \label{tab:placeholder}
    \centering
    %\small
    \begin{tabular}{|c|c|c|c|}
    \hline
     \makecell{\textbf{$(r,g)$-Moore} \\ \textbf{cage}}
       & \textbf{Graph} & $\boldsymbol{\chi_{\stackrel{}{L}}}$ & $\boldsymbol{\chi_{\stackrel{}{NL}}}$ \\

     \hline \hline
      $(n-1,3)$   & $K_n$ & $n$ \cite{Ch} & $n$ \cite{AGHMP2}\\ \hline 
      $(r=n/2,4)$  & $K_{r,r}$ & $n$ \cite{Ch}  & $n$ \cite{AGHMP2} \\ \hline
      $(2,n)$  & $C_n$ & \makecell{
      3 ($n$ odd),  4 ($n$ even) \cite{Ch} }& see Th. \ref{xnlCnKnP} \cite{aghmptrees}\\ \hline
      (3,5)   & Petersen & 4 \cite{S} & 4 \\ \hline
      (7,5)  & Hoffman-Singleton & [6,7] * & [6,7] * \\ \hline
      (3,6)  & Heawood ($G_2$)& 5 * & 5 *\\ \hline
      (4,6)   & $G_3$ & 5 * & 5 *\\ \hline
      (5,6)  & $G_4$ & [5,6] * & [5,6] *\\ \hline
      (6,6)  & $G_5$ & [6,7] * & [6,7] *\\ \hline
      (q+1,6)  & $G_q$ & $\leq 2q$ * & $\leq 2q$ *\\
      \hline
    \end{tabular}
\end{table}

Some open problems derived from this work are the following:
\begin{enumerate}[i.]
    \item Find the exact value for $\chi_{\stackrel{}{L}} (G_q)$ and $\chi_{\stackrel{}{NL}} (G_q)$ when $q\in\{4,5\}$.
    \item Improve the bounds for both parameters when $q\ge 6$.
    \item Study these parameters for $(r,8)$-Moore cages.
    \item Find the exact value for $\chi_{\stackrel{}{L}} (H)$ and $\chi_{\stackrel{}{NL}} (H)$, where $H$ is the Hoffman-Singleton graph.
\end{enumerate}

Some results of this work were presented at \cite{DMD}.

%%%%%%%%%%%%%%%%%%%%%%%%%%%%%%%%%%%%%
%%%%%%%%%%%%%%%%%%%%%%%%%%%%%%%%%%%%%

\section*{Statements and Declarations}

\subsection*{Funding}

The research of G. A. was supported by the \textit{Secretar\'ia de Ciencia, Humanidades, Tecnolog\'ia e Innovaci\'on} SECIHTI through grant CBF2023-2020-552, and by the \textit{Dirección General de Asuntos del Personal Académico de la Universidad Nacional Aut\'onoma de M\'exico} UNAM-DGAPA through grant PAPIIT IN113324.

The research of N. C. was supported through a postdoctoral fellowship under the \textit{Estancias Posdoctorales por M\'exico} program, funded  by the \textit{Secretar\'ia de Ciencia, Humanidades, Tecnolog\'ia e Innovaci\'on} SECIHTI (CVU: 662742).

The research of D. G. was supported by the \textit{Secretar\'ia de Ciencia, Humanidades, Tecnolog\'ia e Innovaci\'on} SECIHTI through grant CBF-2025-G-1435.

\begin{sloppypar}
    The research of C. H. was supported by the \textit{Ministerio de Ciencia, Innovaci\'on y Universidades} and the \textit{Agencia Estatal de Investigaci\'on} MICIU/AEI/10.13039/501100011033 through grant PID2023-150725NB-I00, and by the \textit{Generalitat de Catalunya} through grant DGR2025-SGR-00019.
\end{sloppypar}

\subsection*{Competing interests}
The authors have no relevant financial or non-financial interests to disclose.

\subsection*{Ethics approval and consent to participate}
Not applicable 

\subsection*{Consent for publication}
Not applicable 
\subsection*{Data availability} 
Not applicable 
\subsection*{Materials availability}
Not applicable 
\subsection*{Code availability} 
Not applicable 
\subsection*{Author contribution}
All authors contributed equally to the conception, development,
and writing of this manuscript. All authors read and approved
the final version of the manuscript.

\begin{appendices}
   \section{Algorithm for finding a locating 4-coloring}
\label{appendix A} 

We present an algorithm that searches among all proper 4-colorings of a graph and stops as soon as a locating coloring is found. The algorithm can be readily adapted to search for locating colorings with a larger number of colors.

%for those that are locating. For a larger number of colors, the search loops can be modified accordingly.

\begin{algorithm}[H]
\small
\caption{Search for a locating $4$-coloring}
\label{alg:locating 4}
\begin{algorithmic}[1]

\Require A graph $G=(V,E)$ and an edge $xy\in E$.
\Ensure A locating $4$-coloring of $G$, if one exists,  in which $x$ receives color 1 and $y$ receives color 2.

\State Let $H\gets \overline{G}$.
\State Let $L$ be the family of all cliques of $H$.
    \Comment{Equivalently, all stable sets of $G$.}

\State $L_x\gets\{S\in L:x\in S\}$.
\State $L_y\gets\{S\in L:y\in S\}$. \Comment{$L_x$ and $L_y$ have no element in common as $xy\in E$.}
\State $L_{xy}\gets\{S\in L:x,y\notin S\}$.

%\State $LC\gets\emptyset$.

\ForAll{$A\in L_x$}
    \ForAll{$B\in L_y$}
        \If{$A\cap B=\emptyset$}
            \ForAll{$C\in L_{xy}$}
                \If{$(A\cup B)\cap C=\emptyset$}
                    \State $D\gets V\setminus(A\cup B\cup C)$.
                    \If{$D\in L_{xy}$}
                        \State $\mathcal C\gets(A,B,C,D)$.
                        \If{$\mathcal C$ is a locating coloring of $G$\;}
                        \State \Return $\mathcal{C}$\;
                            %\State $LC\gets LC\cup\{\mathcal C\}$.
                        \EndIf
                    \EndIf
                \EndIf
            \EndFor
        \EndIf
    \EndFor
\EndFor

\State \Return \text{``$G$ admits no locating $4$-coloring''}\;

%\If{$LC=\emptyset$}
%    \State \Return ``$G$ admits no locating $4$-coloring.''
%\Else
%    \State \Return $LC$.
%\EndIf

\end{algorithmic}
\end{algorithm}

\end{appendices}


\bibliography{sn-bibliography}% common bib file

\end{document}